\documentclass[11pt]{article}
\usepackage[a4paper,margin=26mm]{geometry}
\usepackage{amsmath,amssymb,amsthm,mathtools,booktabs,array,microtype}
\usepackage[T1]{fontenc}
\usepackage{lmodern,mathrsfs}
\usepackage{needspace}
\usepackage{placeins}
\usepackage{xcolor,tikz,graphicx}
\usepackage[font=small,labelfont=bf]{caption}
\usetikzlibrary{arrows.meta,calc,positioning,decorations.markings,decorations.pathreplacing,patterns,backgrounds,fit}
\usepackage[colorlinks=true,linkcolor=blue!55!black,citecolor=blue!55!black,urlcolor=blue!55!black]{hyperref}
\newtheorem{theorem}{Theorem}[section]
\newtheorem{lemma}[theorem]{Lemma}
\newtheorem{proposition}[theorem]{Proposition}
\theoremstyle{definition}
\newtheorem{definition}[theorem]{Definition}
\DeclareMathOperator{\Tr}{Tr}
\newcommand{\E}{\mathbb E}
\newcommand{\Z}{\mathbb Z}
\newcommand{\one}{\mathbf 1}
\newcommand{\dd}{\mathrm d}
\numberwithin{equation}{section}
\allowdisplaybreaks[2]
\definecolor{gpInk}{HTML}{203647}
\definecolor{gpBlue}{HTML}{1B6190}
\definecolor{gpTeal}{HTML}{087775}
\definecolor{gpOrange}{HTML}{B75018}
\definecolor{gpGray}{HTML}{576D7C}
\definecolor{gpPale}{HTML}{E1EFF5}
\definecolor{gpSand}{HTML}{FBEBD9}
\definecolor{traceX1}{HTML}{165DAB}
\definecolor{traceX2}{HTML}{BD4F10}
\definecolor{traceX3}{HTML}{007C57}
\tikzset{
  gp/.style={x=1cm,y=1cm,font=\small,text=gpInk,draw=gpInk,line cap=round,line join=round,line width=.8pt,>=Stealth,
    every node/.style={inner sep=1.5pt,outer sep=0pt}},
  gp/head/.style={font=\small},
  gp/note/.style={font=\footnotesize,text=gpGray},
  gp/v/.style={circle,draw=gpInk,fill=white,minimum size=5.4mm,inner sep=0pt,line width=.8pt},
  gp/dot/.style={circle,draw=gpInk,fill=white,minimum size=2mm,inner sep=0pt,line width=.8pt},
  gp/step/.style={draw=gpBlue,line width=1.05pt},
  gp/walk/.style={draw=gpInk,dash pattern=on 3pt off 2pt,line width=.75pt},
  gp/thin/.style={draw=gpGray,line width=.55pt},
  gp/sep/.style={draw=gpGray!38,line width=.45pt},
  gp/arrow/.style={-{Stealth[length=2.1mm,width=1.52mm]}},
  gp/mid/.style={postaction={decorate},decoration={markings,mark=at position #1 with {\arrow{Stealth[length=2mm,width=1.55mm]}}}},
  gp/mid/.default=.57,
  gp/mark/.style={inner sep=0pt,text=gpOrange,font=\large},
  gp/tree/.style={draw=gpTeal,fill=gpTeal!6,line width=.75pt,dash pattern=on 3pt off 1.55pt},
  gp/band/.style={draw=gpPale,line width=5pt,preaction={draw=gpInk,line width=6.3pt}}
}

\title{GOE edge universality for products of real Ginibre matrices}
\author{Dang-Zheng Liu \and Guangyi Zou}
\date{}
\hypersetup{pdftitle={GOE Edge Statistics for products of random matrices},
 pdfauthor={Dang-Zheng Liu and Guangyi Zou},
 pdfsubject={Joint fluctuations of the largest singular values of real Ginibre products}}
\begin{document}
\maketitle

\begin{abstract}
Consider a product of $K$ independent $N\times N$ real Ginibre matrices. For $K=o(N)$, we
prove that after centering and scaling the $k$ largest squared singular values converge
jointly to the $k$ largest points of the GOE Airy point process. In particular, the
largest singular value exhibits GOE Tracy--Widom fluctuations. The proof compares mixed
trace moments of high powers for general \(K\) with those for \(K=1\).
\end{abstract}

\noindent\textbf{Keywords.} Products of random matrices; real Ginibre matrices;
Tracy--Widom law; high moments; ribbon graphs.
\par\noindent\textbf{2020 Mathematics Subject Classification.} 60B20; 05C30; 60F05.

\section{Introduction and main results}\label{sec:introduction}

Limit theorems for random matrices have developed largely along two separate lines of
research since the 1950s, reflecting different underlying questions. The \emph{Wigner
line} \cite{wigner1955characteristic,wigner1958distribution} concerns the global and local
spectral statistics of a single large random matrix in the limit \(N\to\infty\). The
\emph{Furstenberg--Kesten line} \cite{Bellman54,FK60} concerns the asymptotic growth of
products of random matrices as the number of factors \(K\to\infty\), with emphasis on laws
of large numbers and central limit theorems for norms and Lyapunov exponents.

These two lines meet in the study of a random matrix product \( P_N=X_1\cdots X_K, \)
where \(X_1,\ldots,X_K\) are independent \(N\times N\) random matrices. Such products
interpolate between three classical regimes: limit theorems in probability theory
(\(N=1\), \(K\to\infty\)), Lyapunov exponents in dynamical systems (fixed \(N\),
\(K\to\infty\)), and random-matrix universality (fixed \(K\), \(N\to\infty\)). Depending
on the regime, local singular-value statistics exhibit either Gaussian or random-matrix
universality.

Recent progress unifies the Wigner and Furstenberg--Kesten lines through the double limit
\(N\to\infty\), \(K\to\infty\), and raises new questions concerning double-scaling limits,
critical transitions and local spectral statistics.

\subsection{Three regimes of random matrix products}\label{sec:introduction1-1}
Products of random matrices arise naturally in several areas. Both in dynamical systems
and in random neural networks, by the chain rule, the derivative of a composition of \(K\)
smooth random maps is a product of \(K\) random Jacobian matrices \cite{Oseledets68},
\cite{DHSSY26,PS23}. In Schr\"odinger operator theory and the one-dimensional Anderson
model, iterating the eigenvalue equation yields a product of random transfer matrices
\cite{BL85,Bucaj19,Ducatez19}; related models also appear in statistical physics,
including disordered and chaotic dynamical systems \cite{CPV93}. Random walks on matrix
groups form another natural source \cite{BQ16-2,BQ16,LP82}. Products of random matrices
also serve as models in wireless communication such as MIMO networks and in free
probability \cite{MS17,TV04}.

\textbf{Many factors with fixed matrix size.} The study of products of random matrices
begins with Bellman \cite{Bellman54} and the classical paper of Furstenberg and Kesten
\cite{FK60}. For i.i.d. random matrices of fixed size \(N\), the Furstenberg--Kesten law
of large numbers shows that the largest Lyapunov exponent exists almost surely as the
number of factors \(K\to\infty\). Oseledets' multiplicative ergodic theorem then gives the
full Lyapunov spectrum \cite{Oseledets68}. Under suitable proximality assumptions, a local
limit theorem is due to Le Page \cite{LP82}; see Benoist--Quint \cite{BQ16} and
Grama--Quint--Xiao \cite{GramaQuintXiao26} for recent results and further references. For
real and complex Gaussian matrix products, the Lyapunov exponents are known explicitly
\cite{CN84,Forrester13,Newman86}.

\textbf{Fixed number of factors and large matrix size.} A different line of work fixes the
number of factors \(K\) and lets the matrix size \(N\to\infty\). The limiting distribution
of the squared singular values is the Fuss--Catalan law, whose right endpoint is
\(\lambda_K=(K+1)^{K+1}/K^K\) \cite{PZ11,FL15}. For complex Ginibre products, the squared
singular values form a determinantal point process whose correlation kernel admits an
exact double contour integral \cite{AKW13,AIK13,KZ14}. Based on this formula, for fixed
\(K\), Liu, Wang and Zhang established the GUE Tracy--Widom law \cite{LWZ16}. For further
results on products of a fixed number of large random matrices, see
\cite{AIK13,AKW13,Alexeev10,FL16,KKS16,KS14,KZ14,PS23}.

\textbf{Both number of factors and matrix size grow.} Akemann, Burda and Kieburg
\cite[Section~5]{ABK14} and Deift \cite{Deift17} asked about products of random matrices
in the double limit \(N,K\to\infty\). The two limits do not commute at the level of
fluctuations: sending \(K\to\infty\) first leads to the Gaussian law, while sending
\(N\to\infty\) first leads to the Tracy--Widom law. One expects that the largest Lyapunov
exponent changes from a Gaussian law to a Tracy--Widom law \cite{TW94} when \(K\) and
\(N\) are scaled appropriately. This double-limit question has several motivations:
\begin{itemize}
  \item[(1)] high-dimensional dynamical systems
\cite[Chapters~10 and~11]{PikovskyPoliti16};
  \item[(2)] random walks on large matrix groups \cite{BQ16-2};
  \item[(3)] transfer matrices of random band matrices \cite{Drogin25};
  \item[(4)] deep neural networks \cite{Hanin26}.
\end{itemize}

This double-limit question was first solved in the complex Ginibre case by two independent
works \cite{ABK19,ABK20,LWW23}, via the determinantal structure \cite{AKW13,KZ14}. The
ratio \(K/N\) determines three regimes:
\begin{itemize}
  \item[(I)] weakly correlated regime: \(K/N\to\infty\), Gaussian fluctuations;
  \item[(II)] intermediate regime: \(K/N\to\gamma\in(0,\infty)\), critical
statistics;
  \item[(III)] strongly correlated regime: \(K/N\to0\), GUE statistics.
\end{itemize}

Related double-limit phenomena include: a phase transition between Ginibre and Gaussian
local statistics for products of non-Hermitian matrices \cite{LW24}; a Gumbel-to-Gaussian
transition for spectral radii of complex Ginibre and truncated unitary products
\cite{JQ17}; Gaussian global fluctuations for products of invariant random matrices
\cite{GS22}; limit shapes, Gaussian global fluctuations, and critical local limits
interpolating between Airy and deterministic configurations in \(\beta\)-Jacobi product
processes \cite{Ahn22,AP23}; and non-asymptotic and Lyapunov estimates for real Ginibre
and i.i.d. products \cite{HP21,HJ25}. These results point to a common phase transition in
random matrix products and other probabilistic models.

Less is known about local statistics for products of real random matrices, even for real
Ginibre products. Liu, Wang and Wang \cite[Section~3.5, Question~2]{LWW23} asked whether
real Ginibre products exhibit a transition from GOE to Gaussian statistics. We divide the
problem into three regimes according to the ratio \(K/N\). In the weakly correlated regime
\(K/N\to\infty\), a joint Gaussian approximation has been established by Hanin and Paouris
\cite{HP21} in the Gaussian case and by Dong \cite{Dong26} in the truncated orthogonal
case. In the intermediate regime \(K/N\to\gamma\in(0,\infty)\), limiting mixed trace
moments at fixed integer powers were computed in \cite{GKGLT26} and \cite{Ahn22}.

The case of real Ginibre products in the strongly correlated regime \(K=o(N)\) has
remained open. We prove that, after centering and scaling, the \(k\) largest squared
singular values converge jointly to the \(k\) largest points of the GOE Airy point
process. In particular, the largest singular value has GOE Tracy--Widom fluctuations. In
the intermediate regime, mixed trace moments are known, but little is known about the edge
fluctuations. See Section~7 for several applications.

\subsection{Model and main results}
Our primary object is the product of real Ginibre matrices, defined as follows.

\begin{quote}
\noindent\textbf{Real Ginibre Matrix Product Model.} For an integer \(K=K_N\ge1\), let
\(X_1,\ldots,X_K\) be independent \(N\times N\) real Ginibre matrices, each with
independent centered Gaussian entries of variance \(1/N\). Set
\begin{equation*}
  P_N=X_1\cdots X_K.
\end{equation*}
\end{quote}

For the largest eigenvalue of \(P_N P_N^\top\), we define the centering and scaling
parameters
\begin{equation}\label{eq:normalization}
  \lambda_K=\frac{(K+1)^{K+1}}{K^K},\qquad
  c_K=\frac{1}{K}\left(\frac{K+1}{2}\right)^{\frac{1}{3}}.
\end{equation}
For fixed \(K\), \(\lambda_K\) is the right endpoint of the Fuss--Catalan
law~\cite{PZ11,FL15}. Write \(\Tr\) for the unnormalized trace. Our first theorem compares
the mixed trace moments of \(P_N P_N^\top\) with those of \(X_1X_1^\top\).

\begin{theorem}[Mixed trace moment comparison]\label{thm:main}
For any fixed integer $s\ge1$ and constants $0<\tau_1<\tau_2<\infty$, if $K/N \to 0$ as
$N\to \infty$, then, uniformly over all integers $n_1,\ldots,n_s \in [c_K N^{2/3}
\tau_1,c_K N^{2/3} \tau_2]$,

 \begin{equation}\label{eq:main-comparison}
   \E\!\left[\prod_{j=1}^s\Tr \left(\frac{P_N P_N^{\top}}{\lambda_K}\right)^{n_j}\right] - \E\!\left[\prod_{j=1}^s\Tr \left(\frac{X_1X_1^{\top}}{\lambda_1}\right)^{\lfloor n_j/c_K\rfloor}\right]
\longrightarrow 0.
\end{equation}
\end{theorem}

Theorem~\ref{thm:main} gives the joint limit of the $k$ largest squared singular values of
$P_N$ after centering and scaling.

\begin{theorem}[GOE Airy point process]
\label{thm:leading-singular-values}
Let \(s_1\ge\cdots\ge s_N\) be the singular values of \(P_N\). If \(K/N\to0\) as
\(N\to\infty\), then for every fixed \(k\ge1\), the vector
\[
  \left(\frac{2(K+1)}{K}\right)^{\frac{1}{3}}\left(\frac{N}{K}\right)^{\frac{2}{3}}
  \left(\frac{s_1^2}{\lambda_K}-1,\ldots,\frac{s_k^2}{\lambda_K}-1\right)
\]
converges in distribution to the \(k\) largest points of the GOE Airy point process.
\end{theorem}

The very-high-moment method in this paper has many applications to several classes of
random matrix product models. Given any word $w=w_1\cdots w_K\in[K]^K$, the word-product
model $P_w=X_{w_1}\cdots X_{w_K}$ includes important special cases such as the
single-power model \(w=1^K\) and the repeatedly independent product model
\(w=1^{i_1}2^{i_2}\cdots q^{i_q}\). When \(K\) grows slowly, the GOE edge point-process
limit remains valid.

\subsection{Proof strategy }
Earlier work on edge fluctuations used high moments \cite{Peche09,SS98,Sos99,Sos02} and
non-backtracking expansions \cite{FS10,LZ24,LZ25,LZ26,Sodin10} to study the largest
singular values. Here, we apply Wick's formula to the independent factors in
\(\operatorname{Tr}\bigl((P_NP_N^\top)^n\bigr)\), whose associated word has length
\(2Kn\). Since both \(K\) and \(n\) may grow, we require uniform estimates going beyond
the fixed-word counts of \cite{DP21}.

For symmetric Gaussian matrices with a doubly stochastic variance profile, a Chebyshev
moment identity removes tree contributions \cite{FS10,LZ25,Sodin07}. Here the number of
trees that can be attached at a corner depends on the colors of the vertex and its two
neighbors. The same cancellation therefore fails. We therefore use monomials and express
the corner factors in terms of the Fuss--Catalan generating function. We use a
transfer-matrix representation to compare the limits of the diagram functions with those
in the real Wishart case.

\subsection{Organization of the paper}
In Section~\ref{sec:wick} we express the mixed trace moments and joint cumulants as sums
over (connected) ribbon graphs. Two basic concepts, graph reduction and the diagram
function, are introduced. Section~\ref{sec:reconstruction} focuses on the reconstruction
of diagram functions. Section~\ref{sec:coefficients} is devoted to edge kernels and
coefficient estimates. In Section~\ref{sec:sec5} we determine the limits of the diagram
functions; for typical diagrams, these limits are independent of \(K\) after rescaling. In
Section~\ref{sec:cycles-comparison} we return to trees and cycles and prove
Theorems~\ref{thm:main} and~\ref{thm:leading-singular-values}. The last section is devoted
to several applications and extensions.

\paragraph{Notation.}
Write $[s]=\{1,\ldots,s\}$. For a generating function $G(z_1,\ldots,z_s)$, let
$[\boldsymbol z^{\boldsymbol n}]G$ denote the coefficient of $z_1^{n_1}\cdots z_s^{n_s}$
in $G$. All identities between generating functions are understood coefficientwise. The
constants $C,c>0$ may vary from line to line.

\section{Ribbon graphs and diagram functions}\label{sec:wick}
Fix an integer \(s\ge1\), write \(\boldsymbol n=(n_1,\ldots,n_s)\in\Z_{>0}^s\), and set
\(p=\sum_{r=1}^s n_r\). We use \emph{graph} to mean the ribbon graph associated with a
Wick pairing, and \emph{diagram} to mean the reduction of a connected graph obtained by
deleting almost all vertices of degree one or two (Definition~\ref{def:reduction}).

\subsection{Trace polygons and Wick pairings}

We start from the mixed trace moment
\begin{equation}\label{eq:polygon-product}
 \E\!\left[\prod_{r=1}^s\Tr (P_N P_N^\top)^{n_r}\right].
\end{equation}
In the $r$th trace, let $t$ run from $1+\sum_{j<r}n_j$ to $\sum_{j\le r}n_j$. For each
$t$, we label the entries of $P_N P_N^\top$ in trace order by
\begin{equation}\label{eq:polygon-word}
 (t,1,+),\ldots,(t,K,+),(t,K,-),\ldots,(t,1,-),
\end{equation}
where $(t,a,+)$ stands for an entry of $X_a$ and $(t,a,-)$ for an entry of $X_a^\top$.

Consecutive entries share a summation index. For each $t$ the indices run in the order
\[
 i^+_{t,0},\,i^+_{t,1},\,\ldots,\,i^+_{t,K}=i^-_{t,K},\,i^-_{t,K-1},\,\ldots,\,i^-_{t,0}.
\]
If $t'$ follows $t$ in cyclic order in the same trace, then $i^-_{t,0}=i^+_{t',0}$. These
are the only identifications before we take the expectation. Since
\[
 (X_a^\top)_{i^-_{t,a},\,i^-_{t,a-1}}=(X_a)_{i^-_{t,a-1},\,i^-_{t,a}},
\]
the entry at $(t,a,\epsilon)$ is $(X_a)_{i^\epsilon_{t,a-1},\,i^\epsilon_{t,a}}$ for
either sign. Thus
\begin{equation}\label{eq:trace-indices}
 \E\!\left[\prod_{r=1}^s\Tr (P_N P_N^\top)^{n_r}\right]
 =\sum_{\boldsymbol i}\E\!\left[\prod_{t=1}^p\prod_{a=1}^K\prod_{\epsilon\in\{+,-\}}
 (X_a)_{i^\epsilon_{t,a-1},\,i^\epsilon_{t,a}}\right],
\end{equation}
where each of the $2Kp$ free indices in $\boldsymbol i$ runs from $1$ to $N$.

The covariance structure is
\begin{equation}\label{eq:real-cov}
 \E[(X_a)_{ij}(X_b)_{k\ell}]=N^{-1}\delta_{ab}\delta_{ik}\delta_{j\ell},
\end{equation}
where the factor $\delta_{ab}$ allows only pairs from the same matrix. For each $a\in[K]$,
let $\eta_a$ run over pairings of the $2p$ occurrences $(t,+),(t,-)$ of $X_a$, $1\le t\le
p$. Each of the $Kp$ pairs in $\eta=(\eta_1,\ldots,\eta_K)$ contributes $N^{-1}$. Wick's
formula \cite{Isserlis18,Wick50} thus gives

\begin{equation}\label{eq:wick-deltas}
 \E\!\left[\prod_{r=1}^s\Tr (P_N P_N^\top)^{n_r}\right]
 =N^{-Kp}\sum_\eta\sum_{\boldsymbol i}
 \prod_{a=1}^K\prod_{\{(t,\epsilon),(u,\epsilon')\}\in\eta_a}
 \delta_{i^\epsilon_{t,a-1},\,i^{\epsilon'}_{u,a-1}}
 \delta_{i^\epsilon_{t,a},\,i^{\epsilon'}_{u,a}}.
\end{equation}

The two Kronecker deltas in \eqref{eq:wick-deltas} equate the row indices and the column
indices of each pair. Give $i^\epsilon_{t,a}$ the \emph{color} $a$. Place the $2Kn_r$
index positions of trace $r$ around a polygon in cyclic order. For each $t$, the vertex
colors follow
\[
 0,1,\ldots,K-1,K,K-1,\ldots,1,0,
\]
where the final $0$ for $t$ is the initial $0$ for $t'$. The side $(t,a,\epsilon)$ has
color $a$. Its \emph{matrix arrow} points from the row index of $X_a$ to its column index,
hence from color $a-1$ to color $a$.

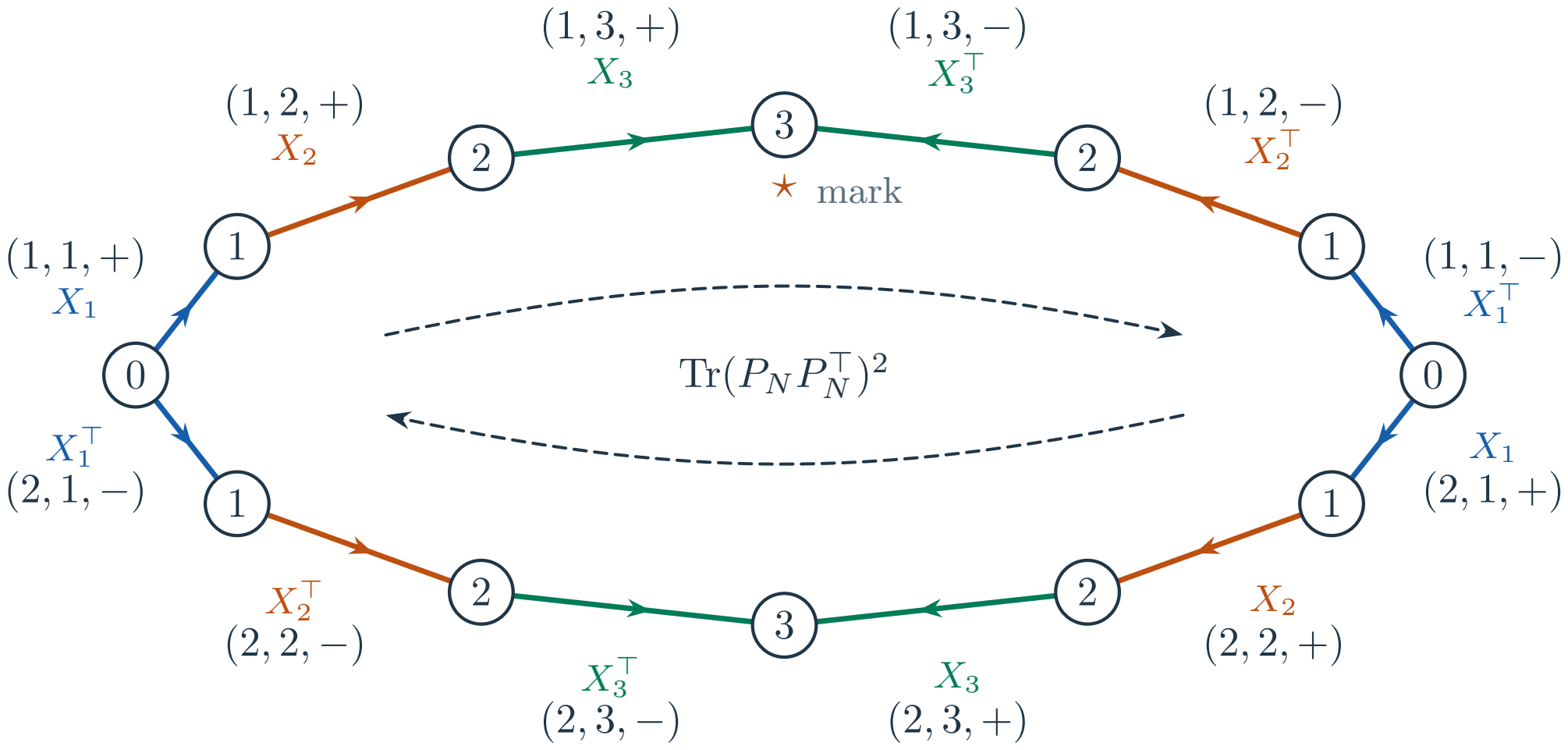
\begin{figure}[htbp]
\centering
\begin{tikzpicture}[gp]
\foreach \i/\x/\y in {0/-5.5/0,1/-4.64/1.09,2/-2.57/1.84,3/0/2.12,4/2.57/1.84,5/4.64/1.09}{
  \coordinate (p\i) at (\x,\y);
  \pgfmathtruncatemacro{\nextpt}{\i+6}
  \coordinate (p\nextpt) at (-\x,-\y);
}
\foreach \a/\b/\c in {0/1/1,1/2/2,2/3/3,6/5/1,5/4/2,4/3/3,6/7/1,7/8/2,8/9/3,0/11/1,11/10/2,10/9/3}
  \draw[gp/step,draw=traceX\c,line width=1.3pt,gp/mid=.56] (p\a)--(p\b);
\foreach \i/\c in {0/0,1/1,2/2,3/3,4/2,5/1,6/0,7/1,8/2,9/3,10/2,11/1}
  \node[gp/v] at (p\i) {$\c$};
\foreach \a/\b/\x/\y/\mat in {1/+/-6.01/.99/X_1,2/+/-4.15/2.29/X_2,3/+/-1.47/2.94/X_3,3/-/1.47/2.94/X_3^\top,2/-/4.15/2.29/X_2^\top,1/-/6.01/.99/X_1^\top}{
  \node at (\x,\y) {$(1,\a,\b)$};
  \node[gp/note,text=traceX\a] at (\x,\y-.38) {$\mat$};
  \node at (-\x,-\y) {$(2,\a,\b)$};
  \node[gp/note,text=traceX\a] at (-\x,-\y+.38) {$\mat$};
}
\node[gp/mark] at (0,1.60) {$\star$};
\node[gp/note,anchor=west] at (.22,1.57) {mark};
\draw[gp/walk,gp/arrow] (-3.38,.34) to[bend left=12] (3.38,.34);
\draw[gp/walk,gp/arrow] (3.38,-.34) to[bend left=12] (-3.38,-.34);
\node at (0,0) {$\Tr (P_N P_N^\top)^2$};
\end{tikzpicture}
\caption{A trace polygon for $K=3$ and $n_1=2$. The solid arrows are the matrix arrows, and the dashed arrows show the boundary walk. The star marks the corner between $(1,3,+)$ and $(1,3,-)$.}
\label{fig:trace-word}
\end{figure}

\begin{figure}[htbp]
\centering
\begin{tikzpicture}[gp]
\draw[gp/sep] (0,-2.02)--(0,2.05);
\foreach \dx/\lab/\name/\lt/\rt in {-3.72/a/Opposite signs/\ell/k,3.72/b/Equal signs/k/\ell}{
  \begin{scope}[xshift=\dx cm]
  \node[gp/head] at (0,1.83) {\textbf{(\lab)}\enspace \name};
  \foreach \x in {-1.1,2.7}
    \draw[gp/thin,densely dotted] (\x,1.05)--(\x,-.28);
  \foreach \y/\ll/\rr in {1.05/i/j,-.28/\lt/\rt}{
    \draw[gp/step,gp/mid] (-1.1,\y)--(2.7,\y);
    \node[gp/dot,label={[fill=white,inner sep=.45pt]above left=-.45mm:{$\ll$}}] at (-1.1,\y) {};
    \node[gp/dot,label={[fill=white,inner sep=.45pt]above right=-.45mm:{$\rr$}}] at (2.7,\y) {};
  }
  \node[anchor=east] at (-1.58,1.05) {$(X_a)_{ij}$};
  \draw[gp/walk,gp/arrow] (-.96,.73)--(2.56,.73);
  \ifdim\dx pt<0pt
    \node[anchor=east] at (-1.58,-.28) {$(X_a^\top)_{k\ell}$};
    \draw[gp/walk,gp/arrow] (2.56,-.60)--(-.96,-.60);
  \else
    \node[anchor=east] at (-1.58,-.28) {$(X_a)_{k\ell}$};
    \draw[gp/walk,gp/arrow] (-.96,-.60)--(2.56,-.60);
  \fi
  \draw[gp/thin,gp/arrow] (.80,-.80)--(.80,-1.15);
  \draw[gp/band] (-1.1,-1.62)--(2.7,-1.62);
  \draw[gp/step,gp/mid] (-1.1,-1.62)--(2.7,-1.62);
  \node[draw=gpInk,fill=white,rounded corners=2.2mm,inner xsep=3pt,minimum height=6.5mm] at (-1.1,-1.62) {$i=\lt$};
  \node[draw=gpInk,fill=white,rounded corners=2.2mm,inner xsep=3pt,minimum height=6.5mm] at (2.7,-1.62) {$j=\rt$};
  \node[gp/note,anchor=east] at (-1.74,-1.62) {glued edge};
  \end{scope}
}
\end{tikzpicture}
\caption{Wick gluing for two sides of color $a$. The matrix arrows must agree after gluing. The two boundary walks run in opposite directions in (a) and in the same direction in (b).}
\label{fig:wick-data}
\end{figure}
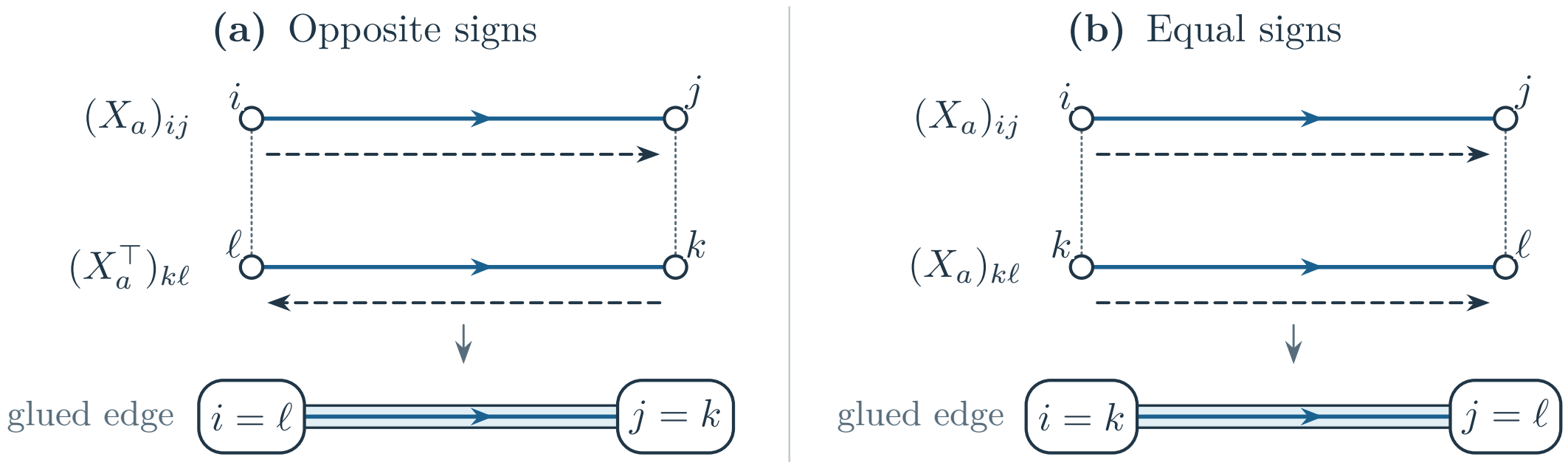

The two Kronecker deltas tell us how to glue paired sides. Identify the two tails of the
matrix arrows and the two heads. Pairing $(X_a)_{ij}$ with $(X_a^\top)_{k\ell}$ gives
$i=\ell$ and $j=k$, whereas pairing it with $(X_a)_{k\ell}$ gives $i=k$ and $j=\ell$
(Figure~\ref{fig:wick-data}).

\begin{definition}[Real Ginibre product ribbon graphs]\label{def:real-ginibre-ribbon}
For the colored polygons associated with the traces in \eqref{eq:polygon-product}, glue
paired sides according to a Wick pairing \(\eta\). The resulting \emph{ribbon graph}
\(\Upsilon\) has one edge for each glued pair of sides and one vertex for each equivalence
class of polygon vertices; it inherits the vertex and edge colors. Each polygon yields a
face with its original label \(r\), boundary orientation, and cyclic ordering of sides.

On face \(r\), set \(t=1+\sum_{j=1}^{r-1}n_j\) and mark the color-\(K\) corner between the
sides \((t,K,+)\) and \((t,K,-)\). This mark records a specific vertex visit, along the
boundary walk starting at the mark, one reads
\[
  (K,-),\ldots,(1,-),(1,+),\ldots,(K,+)
\]
repeated \(n_r\) times; equivalently, the trace starts \(K\) steps before the mark.

Let \(\mathcal R_K(\boldsymbol n)\) be the set of all such ribbon graphs, and let
\(\mathcal R_K^{\mathrm{conn}}(\boldsymbol n)\) be the subset consisting of connected
graphs.
\end{definition}

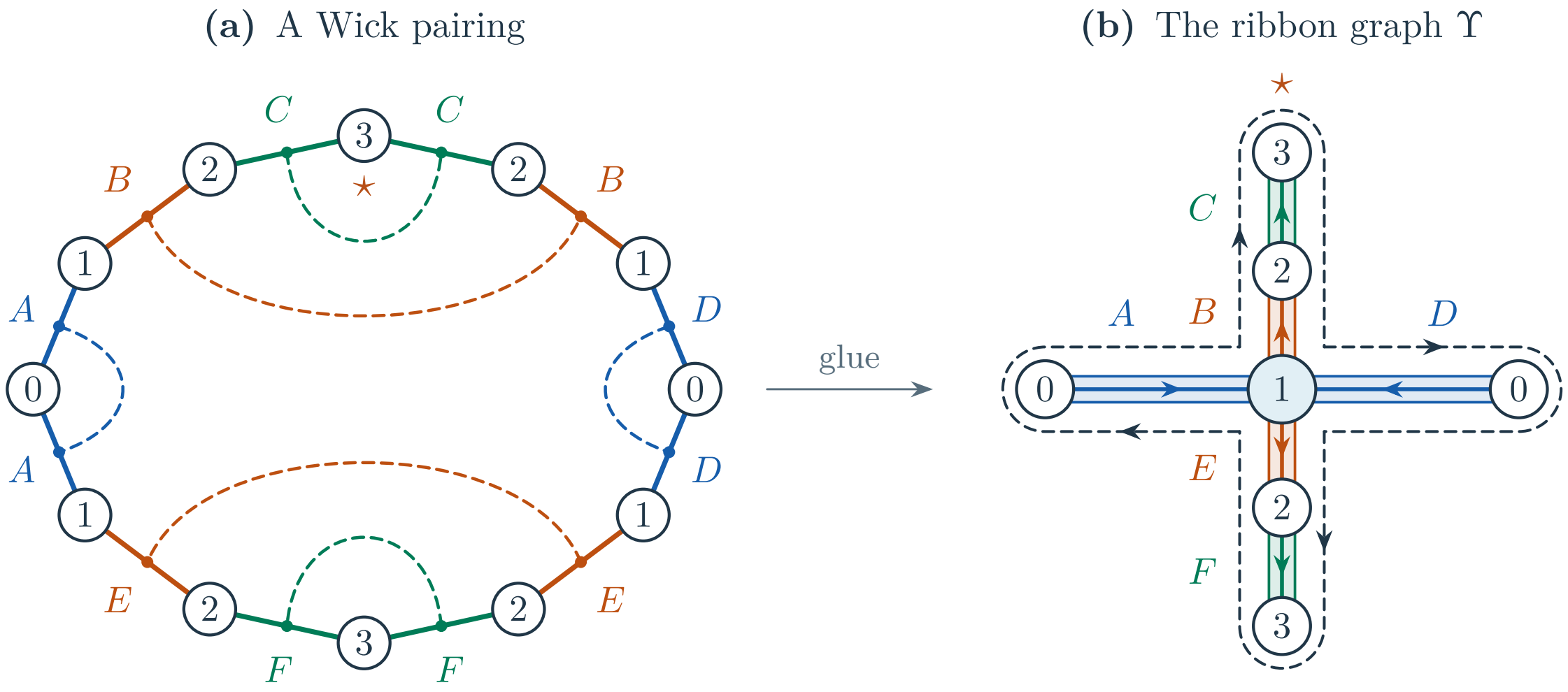
\begin{figure}[htbp]
\centering
\begin{tikzpicture}[gp]
\node at (0,3.42) {\textbf{(a)}\enspace A Wick pairing};
\node at (8.68,3.42) {\textbf{(b)}\enspace The ribbon graph $\Upsilon$};

\foreach \i/\x/\y in {0/-3.13/0,1/-2.64/1.19,2/-1.46/2.08,3/0/2.40,4/1.46/2.08,5/2.64/1.19}{
  \coordinate (q\i) at (\x,\y);
  \pgfmathtruncatemacro{\other}{\i+6}
  \coordinate (q\other) at (-\x,-\y);
}
\foreach \i/\j/\c/\lab/\x/\y in {
  0/1/1/A/-3.24/.76,1/2/2/B/-2.33/1.99,2/3/3/C/-.81/2.65,
  3/4/3/C/.81/2.65,4/5/2/B/2.33/1.99,5/6/1/D/3.24/.76,
  6/7/1/D/3.24/-.76,7/8/2/E/2.33/-1.99,8/9/3/F/.81/-2.65,
  9/10/3/F/-.81/-2.65,10/11/2/E/-2.33/-1.99,11/0/1/A/-3.24/-.76}{
  \draw[draw=traceX\c,line width=1.35pt] (q\i)--(q\j) coordinate[midway] (m\i);
  \node[text=traceX\c] at (\x,\y) {$\lab$};
}
\foreach \i/\j/\c/\x/\y/\u/\v in {
  0/11/1/-2.08/.33/-2.08/-.33,5/6/1/2.08/.33/2.08/-.33,
  1/4/2/-1.52/.38/1.52/.38,7/10/2/1.52/-.38/-1.52/-.38,
  2/3/3/-.63/1.12/.63/1.12,8/9/3/.63/-1.12/-.63/-1.12}{
  \draw[draw=traceX\c,densely dashed,line width=.85pt]
     (m\i) .. controls (\x,\y) and (\u,\v) .. (m\j);
  \foreach \k in {\i,\j} \fill[traceX\c] (m\k) circle (1.6pt);
}
\foreach \i/\c in {0/0,1/1,2/2,3/3,4/2,5/1,6/0,7/1,8/2,9/3,10/2,11/1}
  \node[gp/v,minimum size=4.9mm] at (q\i) {$\c$};
\node[gp/mark] at (0,1.92) {$\star$};
\draw[gp/thin,gp/arrow] (3.81,0)--(5.38,0);
\node[gp/note,above] at (4.59,.09) {glue};

\begin{scope}[xshift=8.68cm]
  \foreach \x/\y/\u/\v/\c/\lab/\tx/\ty in {
    -2.24/0/0/0/1/A/-1.52/.72,2.24/0/0/0/1/D/1.52/.72,
    0/0/0/1.12/2/B/-.75/.74,0/1.12/0/2.24/3/C/-.75/1.72,
    0/0/0/-1.12/2/E/-.75/-.74,0/-1.12/0/-2.24/3/F/-.75/-1.72}{
    \draw[draw=traceX\c,line width=7.7pt] (\x,\y)--(\u,\v);
    \draw[draw=traceX\c!13!white,line width=6.3pt] (\x,\y)--(\u,\v);
    \draw[draw=traceX\c,line width=1.05pt,gp/mid=.58] (\x,\y)--(\u,\v);
    \node[text=traceX\c] at (\tx,\ty) {$\lab$};
  }
  \foreach \a in {0,90,180,270}{
    \begin{scope}[rotate=\a]
      \draw[gp/walk,gp/mid=.23] (-.40,.40)--(-.40,2.24)
        arc[start angle=180,end angle=0,radius=.40cm]--(.40,.40);
    \end{scope}
  }
  \foreach \x/\y/\c in {-2.24/0/0,2.24/0/0,0/1.12/2,0/2.24/3,0/-1.12/2,0/-2.24/3}
    \node[gp/v] at (\x,\y) {$\c$};
  \node[gp/v,minimum size=6.4mm,fill=gpPale] at (0,0) {$1$};
  \node[gp/mark] at (0,2.89) {$\star$};
\end{scope}
\end{tikzpicture}
\caption{In (a) dashed curves join paired sides. Each pair gives the edge with the same letter in (b). From the star, the clockwise boundary walk in (b) reads $C B D D E F F E A A B C$, as in (a). The seven free indices and six covariance factors give $N^{7-6}=N$.}
\label{fig:wick-example}
\end{figure}

Figure~\ref{fig:wick-example} shows a Wick pairing of the polygon in
Figure~\ref{fig:trace-word}. Gluing the two sides labeled $A$, namely $(1,1,+)$ and
$(2,1,-)$, identifies the two vertices of color $1$ on the left. Gluing the sides labeled
$D$ does the same on the right. The pair $B$ then identifies the two resulting vertices,
giving the central vertex in (b).

Two sides with opposite signs are glued so as to traverse their common edge in opposite
directions; two sides with equal signs traverse it in the same direction. The latter
gluing is permitted in the real case, so the resulting ribbon graph need not be
orientable. For the polygon construction in matrix models, see
\cite{Bessis,Harer,Hooft,lando2004graphs}; for gluings that allow twists, see
\cite{Bryc,buryak2017matrix,Mulase}. Recently, Dartois and Rahman \cite{DR26} used colored
polygons for Hermitised and antisymmetrised matrix product models.

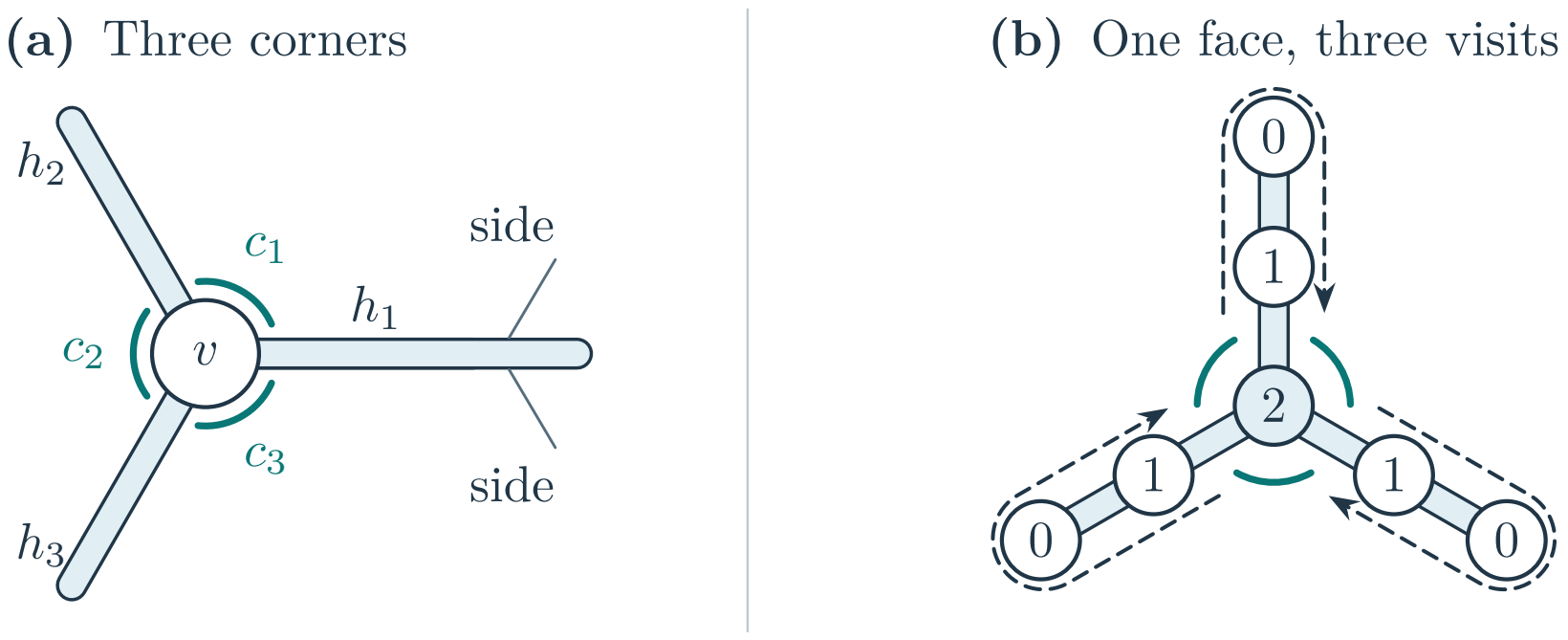
\begin{figure}[htbp]
\centering
\begin{tikzpicture}[gp]
\draw[gp/sep] (0,-1.92)--(0,2.38);
\begin{scope}[xshift=-3.75cm]
  \node at (0,2.15) {\textbf{(a)}\enspace Three corners};
  \foreach \a in {0,120,240} \draw[gp/band] (0,0)--(\a:1.85);
  \draw[gp/band] (0,0)--(2.57,0);
  \filldraw[fill=white,draw=gpInk] (0,0) circle (.37);
  \node at (0,0) {$v$};
  \foreach \a/\i in {60/1,180/2,300/3}{
    \draw[gpTeal,line width=1.35pt] (\a-36:.5) arc[start angle=\a-36,end angle=\a+36,radius=.5cm];
    \node[text=gpTeal] at (\a:.84) {$c_{\i}$};
  }
  \node[above] at (1.18,.12) {$h_1$};
  \node[left] at (-.9,1.32) {$h_2$};
  \node[left] at (-.9,-1.32) {$h_3$};
  \foreach \s in {1,-1}\draw[gp/thin] (2.1,\s*.11)--(2.42,\s*.65);
  \node at (2.12,.9) {side};
  \node at (2.12,-.9) {side};
\end{scope}
\begin{scope}[xshift=3.64cm,yshift=-.36cm]
  \node at (0,2.51) {\textbf{(b)}\enspace One face, three visits};
  \foreach \a in {90,210,330}{
    \begin{scope}[rotate=\a]
     \draw[gp/band] (0,0)--(1.86,0);
     \draw[gp/walk,gp/arrow] (.64,.35)--(1.84,.35) arc[start angle=90,end angle=-90,radius=.35cm]--(.64,-.35);
    \end{scope}
    \node[gp/v] at (\a:.96) {$1$};
    \node[gp/v] at (\a:1.86) {$0$};
  }
  \node[gp/v,fill=gpPale] at (0,0) {$2$};
  \foreach \a in {30,150,270}
    \draw[gpTeal,line width=1.35pt] (\a-29:.53) arc[start angle=\a-29,end angle=\a+29,radius=.53cm];
\end{scope}
\end{tikzpicture}
\caption{The corners $c_1,c_2,c_3$ lie between consecutive half-edges. In (b) the boundary of a single face visits the vertex of color $2$ three times, once at each corner.}
\label{fig:ribbon-corners}
\end{figure}

Below we define half-edges and corners.
\begin{definition}[Half-edges and corners]\label{def:corners}
Each edge is split at its midpoint into two \emph{half-edges}; each half-edge consists of
one endpoint of the edge together with the half-segment joining it to the midpoint, and
the two half-edges carry the two orientations of the edge. Each edge also has two sides
lying along the face boundaries. A \emph{corner} is an occurrence of a vertex between two
consecutive sides along a face boundary. A vertex of degree \(d\) has \(d\) corners. The
two half-edges of a loop are counted separately, and the two sides of an edge are counted
separately even when they lie on the same face (Figure~\ref{fig:ribbon-corners}).
\end{definition}

Let $\Pi_s$ be the set of partitions of $[s]$. The joint cumulant of random variables
$Z_1,\ldots,Z_s$ with the required moments is
\begin{equation}\label{eq:cumulant-definition} \kappa\big(Z_1,\ldots,Z_s\big) =\sum_{\pi\in\Pi_s}(-1)^{|\pi|-1}(|\pi|-1)! \prod_{B\in\pi}\E\!\left[\prod_{r\in B}Z_r\right]. \end{equation}
For later use, recall
also the inverse moment--cumulant relation
\begin{equation}\label{eq:moment-cumulant}
  \mathbb E\!\left[\prod_{r=1}^s Z_r\right]
  =\sum_{\pi\in\Pi_s}\prod_{B\in\pi}
    \kappa(Z_r:r\in B).
\end{equation}

\begin{proposition}[Wick expansion]\label{prop:wick}
The mixed moments and joint cumulants have the following expansions.
\begin{align}
 \mathbb E\!\left[\prod_{r=1}^s\Tr (P_N P_N^{\top})^{n_r}\right]
   &=\sum_{\Upsilon\in\mathcal R_K(\boldsymbol n)}
     N^{|V(\Upsilon)|-K\sum_{r=1}^s n_r},\label{eq:wick-moment}\\
 \kappa\!\left(\Tr (P_N P_N^{\top})^{n_1},\ldots,
   \Tr (P_N P_N^{\top})^{n_s}\right)
   &=\sum_{\Upsilon\in\mathcal R_K^{\mathrm{conn}}(\boldsymbol n)}
     N^{|V(\Upsilon)|-K\sum_{r=1}^s n_r}.\label{eq:wick-connected}
\end{align}
\end{proposition}

\begin{proof}
Fix a pairing $\eta$ in \eqref{eq:wick-deltas}. The product of Kronecker deltas is one precisely when the summation indices are constant on each equivalence class of polygon vertices. Indices at distinct vertices may take the same value. Each vertex therefore has $N$ choices independently of the others, and the sum over $\boldsymbol i$ gives $N^{|V(\Upsilon)|}$. Including the covariance factors gives the weight $N^{|V(\Upsilon)|-Kp}$.

Conversely, the face labels, boundary directions and marks determine every position $(t,a,\epsilon)$ by \eqref{eq:polygon-word}. The two sides of each edge then recover the paired positions, even when both sides lie on the same face. Hence each graph in $\mathcal R_K(\boldsymbol n)$ occurs exactly once. This proves \eqref{eq:wick-moment}.

For the cumulant, let $\pi_0$ be the partition of $[s]$ in which two faces belong to the same block if and only if they lie in the same connected component of $\Upsilon$. Write $q=|\pi_0|$. In the product of moments indexed by $\pi$ in \eqref{eq:cumulant-definition}, a Wick pair can join only faces in the same block of $\pi$. Thus $\eta$ contributes if and only if $\pi$ is coarser than or equal to $\pi_0$, written $\pi\ge\pi_0$. In that case, restricting $\eta$ to each block gives exactly one term with the same weight as before.

To form a partition $\pi\ge\pi_0$ with $j$ blocks, we divide the $q$ connected components into $j$ nonempty groups. The faces in each group form one block of $\pi$. The number of choices is the Stirling number of the second kind  $\genfrac{\{}{\}}{0pt}{}{q}{j}$. Hence the coefficient of $\eta$ in the cumulant is
\[ \sum_{\pi\ge\pi_0}(-1)^{|\pi|-1}(|\pi|-1)! =\sum_{j=1}^{q}
(-1)^{j-1}(j-1)!\,\genfrac{\{}{\}}{0pt}{}{q}{j}=\one_{\{q=1\}}. \]
The last equality follows from the standard identity for Stirling numbers of
the second kind (see also \cite[Theorem~6, Eq.~(39)]{Adell22} with
\(Y\equiv1\), whose only nonzero cumulant is its mean). Thus only connected
graphs contribute, proving \eqref{eq:wick-connected}.
\end{proof}

\subsection{Graph reduction}

\begin{figure}[htbp]
\centering
\begin{tikzpicture}[gp]
\foreach \dx/\stage/\lab/\titletext/\nv/\ne in {0/1/a/Graph $\Upsilon$/18/19,5.14/2/b/Core/11/12,10.28/3/c/Diagram $\Gamma$/3/4}{
 \begin{scope}[xshift=\dx cm]
  \node at (0,2.97) {\textbf{(\lab)}\enspace \titletext};
  \foreach \yy/\name in {1.44/t,0/m,-1.44/b}{
    \draw[gp/band] (-1.66,0) .. controls (-.96,\yy) and (.96,\yy) .. (1.66,0)
      coordinate[pos=.25] (\name L) coordinate[pos=.5] (\name C) coordinate[pos=.75] (\name R);
  }
  \ifnum\stage=1
    \draw[gpTeal,line width=1.25pt] (tC)--(0,1.55)--(-.68,2.12) (0,1.55)--(.68,2.12)--(.68,2.51)
      (bL)--(-1.02,-1.43)--(-1.56,-1.98) (-1.02,-1.43)--(-.48,-1.98);
    \foreach \p in {(0,1.55),(-.68,2.12),(.68,2.12),(.68,2.51),(-1.02,-1.43),(-1.56,-1.98),(-.48,-1.98)}
      \node[gp/dot,draw=gpTeal] at \p {};
    \node[gp/mark] at (-.87,2.34) {$\star$};
  \else
    \node[gp/mark] at (0,1.40) {$\star$};
  \fi
  \ifnum\stage<3
   \foreach \p in {tL,tR,mL,mC,mR,bL,bC,bR}\node[gp/dot] at (\p) {};
  \fi
  \node[gp/dot] at (tC) {};
  \foreach \x in {-1.66,1.66} \node[gp/dot,minimum size=3.2mm,fill=gpPale] at (\x,0) {};
  \node[gp/mark] at (-1.18,.32) {$\star$};
  \node[gp/mark] at (1.18,-.32) {$\star$};
  \node at (0,-2.47) {$(|V|,|E|)=(\nv,\ne)$};
 \end{scope}
}
\foreach \x/\op in {2.57/prune,7.71/suppress}{
  \draw[gp/thin,gp/arrow] (\x-.58,0)--(\x+.58,0);
  \node[gp/note,above] at (\x,.10) {\op};
}
\end{tikzpicture}
\caption{Pruning moves the mark on the upper tree to its root corner. The other two marks stay at the vertices of degree three. Of the nine degree-two vertices in (b), only the marked one survives. Throughout, $h=|E|-|V|=1$.}
\label{fig:reduction}
\end{figure}
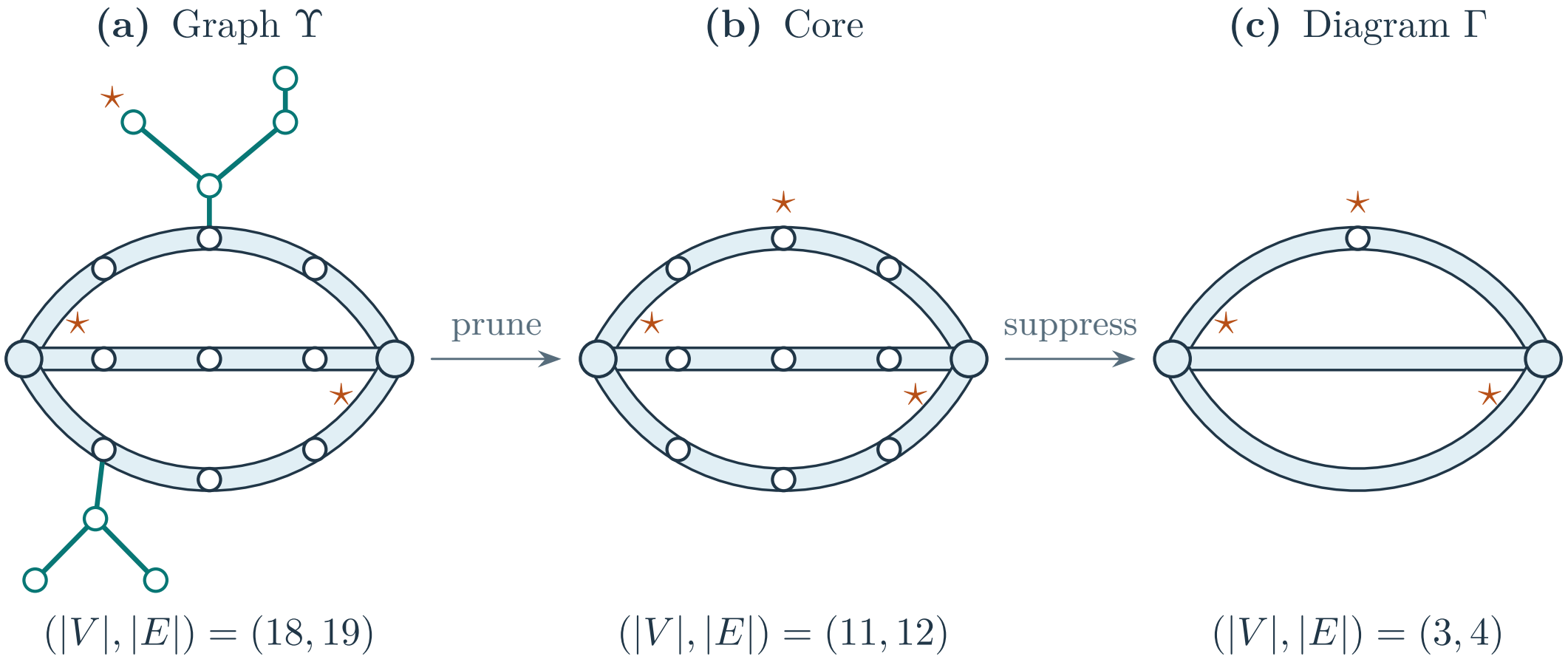

\begin{definition}[Graph reduction]\label{def:reduction}
Reduce a connected ribbon graph as follows.
\begin{enumerate}
\item Prune attached trees by repeatedly contracting an edge incident to a degree-one vertex. Each mark in a pruned tree passes to its root corner. Call the remaining graph the \emph{core}.
\item Set aside graphs whose core has no edges or is a single cycle.
\item In every other core, suppress each unmarked degree-two vertex by joining its two incident edges.
\end{enumerate}
The \emph{chain} of a resulting edge is the sequence of core edges it replaces. In Figure~\ref{fig:reduction}, the mark on the top path splits that path into two chains. We then forget the colors and retain the ribbon structure, face labels, directions, and marks. Denote this diagram by $(\Gamma,\zeta)$, where $\zeta=(\zeta_1,\ldots,\zeta_s)$ records its marked corners.
\end{definition}

This marked version of the ribbon-graph reduction was used in
\cite{Okounkov,LZ25}. Pruning a graph that contains a cycle leaves its unique
maximal subgraph of minimum degree at least two, while pruning a tree leaves a
single vertex.

\begin{definition}[Diagrams]\label{def:reduced}
A diagram is a connected ribbon graph of minimum degree two that is not a cycle. Each labeled, directed face has one marked corner, and every degree-two vertex carries a mark. Set $e=|E(\Gamma)|$ and define the excess by $h=e-|V(\Gamma)|$. A diagram with $s$ faces is \emph{typical} if $e=3h+s$.

Let $\mathcal D_{s,h}$ be the set of diagrams with $s$ faces and excess $h$. Write $\mathcal D_s=\bigcup_{h\ge1}\mathcal D_{s,h}$ and let $\mathcal D_s^*$ be the set of typical diagrams in $\mathcal D_s$.
\end{definition}
Each reduction step removes as many edges as vertices, so it preserves the excess $h$ and the Wick weight. Trees have excess $h=-1$, and cycles have excess $h=0$.

\begin{lemma}\label{lem:diagram-size}
A diagram with $s$ faces and excess $h$ has at most $3h+s$ edges. Equality holds if and only if its $s$ marks lie at distinct vertices of degree two and every other vertex has degree three.
\end{lemma}

\begin{proof}
Let $b$ be the number of degree-two vertices. Each carries a mark, so $b\le s$. The degree sum gives
\[ 2h=\sum_{v\in V(\Gamma)}(\deg(v)-2)\ge |V(\Gamma)|-b. \]
Hence $e=h+|V(\Gamma)|\le3h+b\le3h+s$. Equality holds precisely when $b=s$ and all remaining vertices have degree three.
\end{proof}

\subsection{The diagram function}

\begin{definition}[Diagram function]\label{def:diagram-function}
For a connected graph $\Upsilon$ of positive excess, write $\operatorname{red}(\Upsilon)$ for its reduction in Definition \ref{def:reduction}. For $(\Gamma,\zeta)\in\mathcal D_{s,h}$, let
\[ F_{K,\Gamma,\zeta}(\boldsymbol n) =\#\{\Upsilon\in\mathcal R_K^{\rm conn}(\boldsymbol n): |E(\Upsilon)|-|V(\Upsilon)|=h,\ \operatorname{red}(\Upsilon)=(\Gamma,\zeta)\}, \]
which   counts the graphs that reduce to $(\Gamma,\zeta)$. Let $\mathcal T_K(\boldsymbol n)$ and $\mathcal C_K(\boldsymbol n)$ denote the trees and cycles in $\mathcal R_K^{\rm conn}(\boldsymbol n)$, respectively.
\end{definition}

\begin{proposition}[Diagram expansion]\label{prop:reduced-expansion}
\begin{equation}\label{eq:connected-reduced}
\begin{aligned}
 & \kappa\!\left(\Tr (P_N P_N^{\top})^{n_1},\ldots,\Tr (P_N P_N^{\top})^{n_s}\right)\\
 &\qquad = N\,\#\mathcal T_K(\boldsymbol n) +\#\mathcal C_K(\boldsymbol n)+\sum_{h\ge 1}N^{-h}\!\sum_{(\Gamma,\zeta)\in\mathcal{D}_{s,h}} F_{K,\Gamma,\zeta}(\boldsymbol n). \end{aligned}
 \end{equation}
\end{proposition}

\begin{proof}
Group the connected graphs in Proposition~\ref{prop:wick} by their reductions. Trees have weight $N$ and cycles have weight one. For $h>0$, the graphs that reduce to a given diagram contribute $N^{-h}F_{K,\Gamma,\zeta}(\boldsymbol n)$.
\end{proof}

\FloatBarrier
\section{Reconstructing diagram functions}\label{sec:reconstruction}

To count the preimages of a fixed diagram, we first reconstruct the chain along
each edge by choosing a color path, and then attach trees to the corners of the
resulting graph. As a central result of this section,
Proposition~\ref{prop:reconstruction} gives the generating function for these
choices.

\subsection{Trees and corner factors}\label{sec:tree-slots-full}
Before pruning, the vertex colors along a face follow the periodic walk
\begin{equation}\label{eq:tree-color-word}
  0\to1\to\cdots\to K\to\cdots\to1\to0.
\end{equation}
This leads to the notion of Fuss--Catalan trees.

\begin{definition}[Fuss--Catalan trees and generating function]\label{def:fuss-catalan}
A \emph{Fuss--Catalan tree} is a rooted tree whose vertices are colored by
elements of \(\{0,\ldots,K\}\). Its boundary walk starts at a root corner of
color \(0\), follows complete periods of the periodic color word
\eqref{eq:tree-color-word}, and traverses each edge exactly twice.

Let \(T\) be a Fuss--Catalan tree with \(|E(T)|=mK\) edges, where
\(m\in\mathbb Z_{\ge0}\), and define its weight by
\[
  w(T)=z^m=z^{|E(T)|/K}.
\]
The \emph{Fuss--Catalan generating function} is
\[
  G_K(z)=\sum_T z^{|E(T)|/K},
\]
where the sum runs over all Fuss--Catalan trees, including the empty tree with
no edges, which has weight \(z^0=1\).
\end{definition}

\begin{figure}[htbp]
\centering
\begin{tikzpicture}[gp]
\node at (2.01,1.05) {\textbf{(a)}\enspace First ascent};
\foreach \i in {0,1,2}
  \draw[gp/step,gp/mid=.56] (1.34*\i,0)--++(1.34,0);
\foreach \i in {0,...,3} \node[gp/v] at (1.34*\i,0) {$\i$};
\foreach \i in {0,1,2}
  \draw[gpOrange,line width=.9pt] (1.34*\i+.85,-.25)--++(.16,.5);
\node at (2.01,-.78) {$3$ edges, weight $z$};
\draw[gp/thin,gp/arrow] (4.76,-.25)--(6.09,-.25);
\node[gp/note,above] at (5.42,-.18) {cut};
\node at (10.13,1.05) {\textbf{(b)}\enspace Four rooted trees};
\foreach \i in {0,...,3}{
  \begin{scope}[shift={(7.19+1.96*\i,.34)}]
    \draw[gp/tree] (0,0)--(-.86,-1.51)--(.86,-1.51)--cycle;
    \node[gp/v] at (0,0) {$\i$};
    \node[text=gpTeal] at (0,-1.09) {$G_3$};
  \end{scope}
}
\end{tikzpicture}
\caption{Cutting the three edges of the first ascent leaves four rooted trees. Each dashed triangle contributes $G_3(z)$, so the nonempty trees contribute $zG_3(z)^4$.}
\label{fig:first-path-full}
\end{figure}
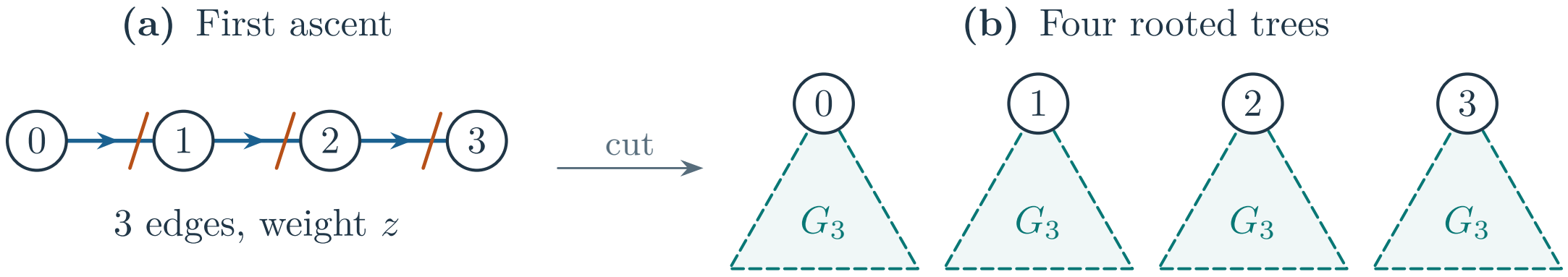

Moving the root along the walk shows that the number of trees of each size is
independent of the starting position in the color period. For a nonempty tree
rooted at color \(0\), the first \(K\) steps of its boundary walk form the path
\(0\to1\to\cdots\to K\). Deleting the edges of this path leaves \(K+1\) rooted
trees, each following complete color periods from its starting position
(Figure~\ref{fig:first-path-full}). Thus the Fuss--Catalan generating function satisfies the well-known algebraic
equation
\begin{equation}\label{eq:tree-full-recursion}
  G_K(z)=1+zG_K(z)^{K+1},\qquad G_K(0)=1.
\end{equation}
See, e.g., \cite{Raney1960,PZ11,FL15}.

The Fuss--Catalan generating function also yields the Raney numbers; the formula
in \eqref{eq:raney} below is taken from \cite[equation~(3.3.3)]{Gessel16}.
\begin{definition}[Raney numbers]\label{def:raney-numbers}
For integers \(m,d\ge0\), the \emph{Raney number}
\(R_K(m,d):=[z^m]G_K(z)^d\) counts ordered \(d\)-tuples of Fuss--Catalan trees
with \(Km\) edges in total, with   the explicit formula
\begin{equation}\label{eq:raney}
  R_K(m,d)=\frac{d}{(K+1)m+d}\binom{(K+1)m+d}{m}
  \quad(d\ge1),
  \qquad
  R_K(m,0)=\one_{\{m=0\}}.
\end{equation}
We set \(R_K(m,d)=0\) for \(m<0\).
\end{definition}

The generating function for the trees that can be attached at a corner depends
only on the color of the vertex and the colors of its two neighbors.

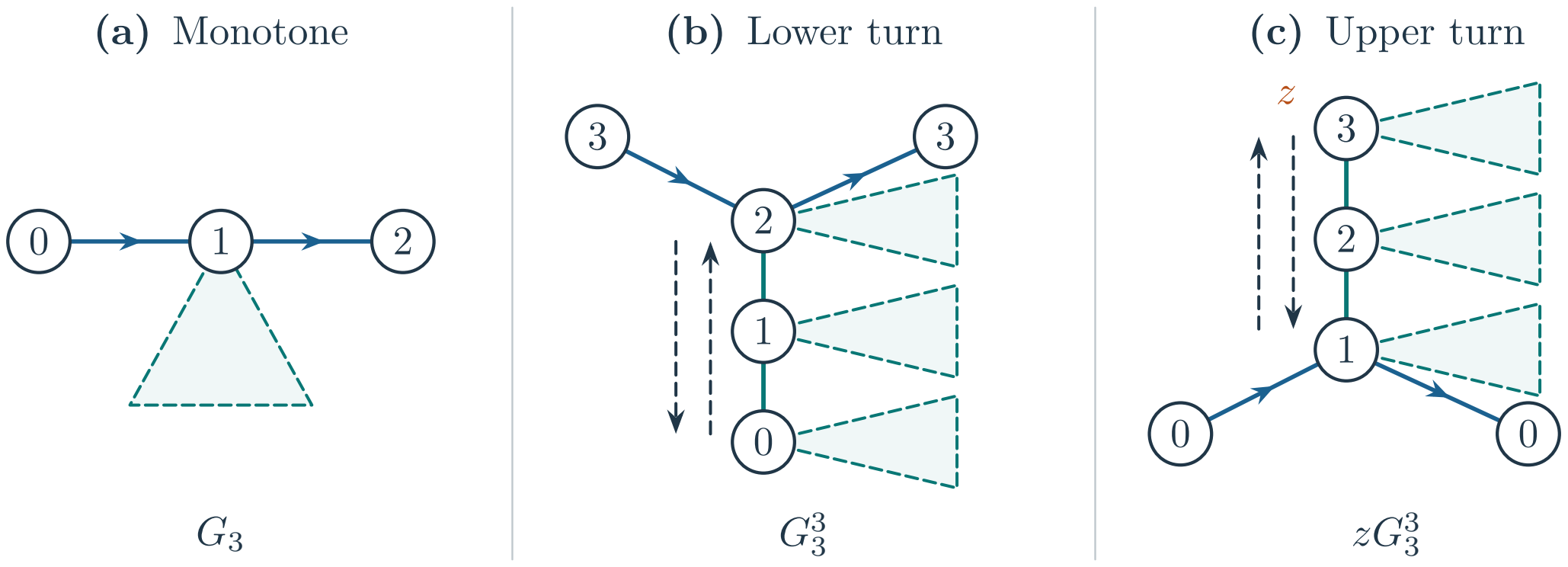
\begin{figure}[htbp]
\centering
\begin{tikzpicture}[gp]
\foreach \x in {2.53,7.59} \draw[gp/sep] (\x,-2.38)--(\x,2.41);
\foreach \dx/\ab/\titletext/\wt in {0/a/Monotone/G_3,5.06/b/Lower turn/G_3^3,10.12/c/Upper turn/zG_3^3}{
 \begin{scope}[xshift=\dx cm]
 \node at (0,2.18) {\textbf{(\ab)}\enspace \titletext};
 \node at (0,-2.16) {$\wt$};
 \ifdim\dx pt=0pt
   \draw[gp/step,gp/mid] (-1.58,.38)--(0,.38);
   \draw[gp/step,gp/mid] (0,.38)--(1.58,.38);
   \draw[gp/tree] (0,.38)--(-.79,-1.04)--(.79,-1.04)--cycle;
   \foreach \i in {0,1,2} \node[gp/v] at (1.58*\i-1.58,.38) {$\i$};
 \else
   \ifdim\dx pt<6pt \def\sgn{1}\def\colA{3}\def\colB{2}\def\colC{1}\def\colD{0}
   \else \def\sgn{-1}\def\colA{0}\def\colB{1}\def\colC{2}\def\colD{3}\fi
   \begin{scope}[yscale=\sgn]
    \draw[gp/step,gp/mid] (-1.79,1.29)--(-.35,.56);
    \draw[gp/step,gp/mid] (-.35,.56)--(1.23,1.29);
    \draw[gpTeal,line width=1.1pt] (-.35,.56)--(-.35,-1.36);
    \draw[gp/walk,gp/arrow] (-1.11,.38)--(-1.11,-1.29);
    \draw[gp/walk,gp/arrow] (-.81,-1.29)--(-.81,.38);
    \foreach \y/\c in {.56/\colB,-.40/\colC,-1.36/\colD}{
      \draw[gp/tree] (-.35,\y)--(1.33,\y+.4)--(1.33,\y-.4)--cycle;
      \node[gp/v] at (-.35,\y) {$\c$};
    }
    \foreach \x in {-1.79,1.23} \node[gp/v] at (\x,1.29) {$\colA$};
    \ifdim\dx pt>6pt \node[text=gpOrange] at (-.87,-1.65) {$z$};\fi
   \end{scope}
 \fi
 \end{scope}
}
\end{tikzpicture}
\caption{The three passages for $K=3$. Here and in Figure~\ref{fig:mark-visits}, arrows follow the boundary walk. Each triangle contributes $G_3(z)$. The forced path in (c) reaches color $3$, giving the extra factor $z$.}
\label{fig:corner-slots-full}
\end{figure}

\begin{definition}[Corner passages]\label{def:corner-full}
At a corner of color $i$ with neighboring colors $a,b$, the passage is \emph{monotone} if $a\ne b$, a \emph{lower turn} if $a=b=i+1$, and an \emph{upper turn} if $a=b=i-1$.
\end{definition}
At a turn, we first restore the path needed to complete the color period. We call it the \emph{forced path}. In Figure~\ref{fig:corner-slots-full}(c), for example, inserting this path changes $0\to1\to0$ into $0\to1\to2\to3\to2\to1\to0$. The table below counts the visits to $K$ before we attach independent rooted trees along this path.

\begin{lemma}[Corner factors]\label{lem:corner-full}
At a corner $\sigma$, let $d$ count the tree attachment sites, and let $t$ count the forced color-$K$ corners, including the original corner when it has color $K$. The \emph{corner factor} $C_\sigma(z)=z^tG_K(z)^d$ is the generating function for the trees attached at $\sigma$. Here $z$ counts color-$K$ corners in the restored piece, and $t,d$ are given by
\begin{equation}\label{eq:corner-full} \begin{array}{c|c|c|c|c}
 \text{passage at }i&\text{range}&t&d&\text{corner factor $C_\sigma(z)$}\\ \hline
 \text{monotone}&1\le i<K&0&1&G_K(z)\\
 \text{lower turn}&0\le i<K&0&i+1&G_K(z)^{i+1}\\
 \text{upper turn}&1\le i\le K&1&K-i+1&zG_K(z)^{K-i+1}.
 \end{array} \end{equation}
\end{lemma}

\begin{proof}
See Figure~\ref{fig:corner-slots-full}. At a monotone passage, the walk through the attached tree follows complete color periods, so the tree contributes one factor $G_K$.

At a lower turn, the walk must reach $0$ before returning to $i$. Cutting the forced path leaves one rooted tree at each color $0,\ldots,i$. We read these trees on the way back.

At an upper turn, the walk must reach $K$ before returning to $i$. Cutting the path leaves one rooted tree at each color $i,\ldots,K$. The turn at $K$ contributes an extra factor $z$. For $i=K$, the path is empty and the corner itself contributes this factor.
\end{proof}

\FloatBarrier
\subsection{Reconstruction formula}
\label{rt-reconstruction}

\begin{definition}[Endpoint assignments]\label{def:endpoint-assignment}
Fix a diagram \((\Gamma,\zeta)\in\mathcal D_s\). Choose a color
\(c_v\in\{0,\ldots,K\}\) for each vertex \(v\). At each half-edge \(h\)
incident to \(v\), choose an endpoint condition
\[
  \alpha_h=(c_v,c_v\pm1),
\]
with both colors in \(\{0,\ldots,K\}\); the second color is the color of the
first neighboring vertex along the chain. These choices form an
\emph{endpoint assignment}
\(\mathfrak a=\bigl(\{c_v\},\{\alpha_h\}\bigr)\). Let
\(\mathcal A_K(\Gamma)\) be the set of all such assignments.

Order the two half-edges of each edge \(e=\{h,h'\}\). A \emph{compatible color
path} is a sequence \((c_0,\ldots,c_L)\) with \(L\ge1\),
\(c_j\in\{0,\ldots,K\}\), and \(|c_j-c_{j-1}|=1\), such that
\[
  (c_0,c_1)=\alpha_h,\qquad (c_L,c_{L-1})=\alpha_{h'}.
\]
\end{definition}

Replace each edge by a chain carrying the chosen color path. For every corner
\(\sigma\) of the resulting graph, the corner factor \(C_\sigma(z)\) and the
number \(d_\sigma\) of tree-attachment sites are read from
\eqref{eq:corner-full}.

\begin{definition}
The \emph{edge kernel} \(\mathcal E_{\alpha\beta}(z_1,z_2)\) is the generating
function of nonempty chains with endpoint conditions \(\alpha,\beta\), including
the trees attached at their internal corners. The variables \(z_1,z_2\) count
color-\(K\) corners on the two sides of the chain. For an internal vertex \(v\),
let \(\sigma_1(v),\sigma_2(v)\) be its two corners on the two sides.   Let \(V_{\mathrm{int}}(P)\) be the set of
internal vertices of the color path \(P\). Summing over compatible color paths \(P\) gives
\begin{equation}\label{eq:edge-path-sum}
 \begin{aligned}
 \mathcal E_{\alpha\beta}(z_1,z_2)
 &:=
 \sum_{\substack{P\text{ with endpoint}\\
              \text{conditions }\alpha,\beta}}
 \prod_{v\in V_{\mathrm{int}}(P)}
 C_{\sigma_1(v)}(z_1)C_{\sigma_2(v)}(z_2)\\
 &=
 \sum_{\substack{P\text{ with endpoint}\\
              \text{conditions }\alpha,\beta}}
 \prod_{v\in V_{\mathrm{int}}(P)}
 (z_1z_2)^{t_v}
 \bigl(G_K(z_1)G_K(z_2)\bigr)^{d_v}.
 \end{aligned}
\end{equation}
The product over an empty index set is \(1\) for  a single-edge chain.
\end{definition}

The two corners at an internal vertex \(v\) have the same neighboring colors;
hence they give the same values of \(t_v,d_v\) in \eqref{eq:corner-full}.

Here and in Section~\ref{sec:coefficients}, \(p,q\) denote the exponents on the
two sides of a chain. A color path contributing to the coefficient
\([z_1^pz_2^q]\) has at most \(\min(p,q)\) internal upper turns, since each
such turn contributes a factor \(z_1z_2\). Cutting the path at these turns
leaves at most \(\min(p,q)+1\) pieces. Each piece consists of at most \(K\)
color-decreasing steps followed by at most \(K\) color-increasing steps. This
bounds the path length by \(2K(\min(p,q)+1)\), so each coefficient
\([z_1^pz_2^q]\) is a finite sum.

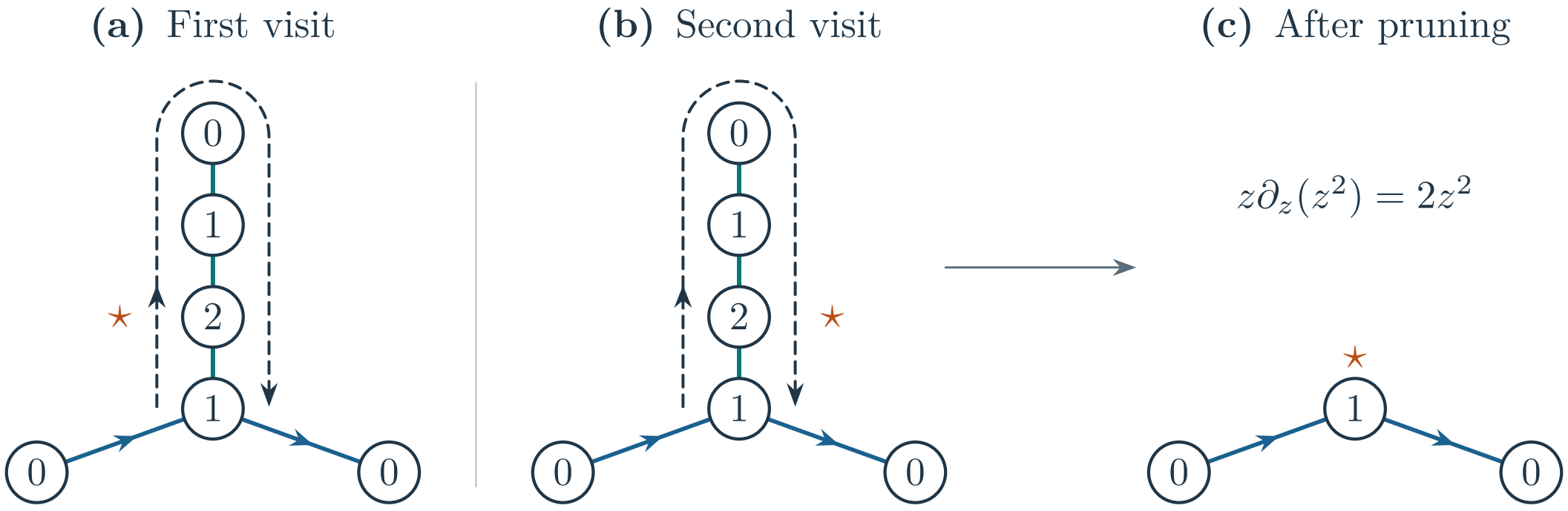
\begin{figure}[htbp]
\centering
\begin{tikzpicture}[gp,y=.9cm]
\foreach \dx/\stage/\lab/\titletext in {0/1/a/First visit,4.69/2/b/Second visit,10.18/3/c/After pruning}{
 \begin{scope}[xshift=\dx cm]
  \node at (0,3.78) {\textbf{(\lab)}\enspace \titletext};
  \draw[gp/step,gp/mid] (-1.57,-.63)--(0,0);
  \draw[gp/step,gp/mid] (0,0)--(1.57,-.63);
  \ifnum\stage<3
    \draw[gpTeal,line width=1.12pt] (0,0)--(0,2.73);
    \draw[gp/walk,gp/mid=.17,gp/arrow] (-.5,.02)--(-.5,2.69)
      arc[start angle=180,end angle=0,radius=.5cm]--(.5,.02);
    \foreach \y/\c in {.91/2,1.82/1,2.73/0} \node[gp/v] at (0,\y) {$\c$};
    \ifnum\stage=1 \node[gp/mark] at (-.83,.91) {$\star$};
    \else \node[gp/mark] at (.83,.91) {$\star$};\fi
  \else
    \node[gp/mark] at (0,.51) {$\star$};
    \node at (0,2.10) {$z\partial_z(z^2)=2z^2$};
  \fi
  \node[gp/v] at (0,0) {$1$};
  \foreach \x in {-1.57,1.57} \node[gp/v] at (\x,-.63) {$0$};
 \end{scope}
}
\draw[gp/sep] (2.345,-.77)--(2.345,3.23);
\draw[gp/thin,gp/arrow] (6.53,1.4)--(8.23,1.4);
\end{tikzpicture}
\caption{For $K=2$ the walk $0,1,2,1,0,1,2,1,0$ visits the same vertex of color $2$ twice. Both choices of mark give the same corner after pruning.}
\label{fig:mark-visits}
\end{figure}

For a corner \(\sigma\) of the diagram, define
\[
  C_\sigma^\zeta(z)=
  \begin{cases}
    z\partial_z C_\sigma(z), & \sigma=\zeta_r\text{ for some }r,\\
    C_\sigma(z), & \text{otherwise}.
  \end{cases}
\]
The operator \(z\partial_z\) counts visits to color \(K\). Two distinct visits
to the same vertex give two possible choices of the mark, as in
Figure~\ref{fig:mark-visits}. Let \(r(\sigma)\) be the face containing the
corner \(\sigma\). For each edge \(e\), let \(r_1(e),r_2(e)\) be the faces on its
two sides; these faces may coincide.

\begin{proposition}[Reconstruction]\label{prop:reconstruction}
For $(\Gamma,\zeta)\in\mathcal D_s$ and $\boldsymbol n\in\mathbb Z_{>0}^s$,
\begin{equation}\label{rt-graph-series} F_{K,\Gamma,\zeta}(\boldsymbol n) =\big[\boldsymbol z^{\boldsymbol n}\big]\sum_{\mathfrak a\in\mathcal A_K(\Gamma)} \prod_{\sigma}C_\sigma^\zeta(z_{r(\sigma)}) \prod_{e=\{h,h'\}}\mathcal E_{\alpha_h\alpha_{h'}} (z_{r_1(e)},z_{r_2(e)}), \end{equation}
where $\sigma$ runs over the corners of $\Gamma$ and $z_r$ counts color-$K$ corners on face $r$.
\end{proposition}

\begin{proof}

Fix \(\mathfrak a\in\mathcal A_K(\Gamma)\), and let
\(C_{\sigma,\mathfrak a}\) be the corner factor determined by the local colors
at \(\sigma\). Each edge kernel counts the compatible chains together with the
trees attached at their internal corners. At a diagram corner \(\sigma\),
\(C_{\sigma,\mathfrak a}\) counts the attached trees. If \(\sigma\) is the
marked corner \(\zeta_{r(\sigma)}\), then
\(z\partial_z C_{\sigma,\mathfrak a}\) also chooses which color-\(K\) corner
of the restored piece represents the original mark. These choices determine a
unique preimage and can be recovered from it. Summing over assignments and
extracting \([\boldsymbol z^{\boldsymbol n}]\) gives
\eqref{rt-graph-series}.
\end{proof}

\FloatBarrier
\section{Edge kernels and coefficient estimates}\label{sec:coefficients}
We compute the edge kernels in \eqref{eq:edge-path-sum} and estimate their coefficients. The leading terms give the limit of the normalized diagram function for each fixed diagram, while the upper bounds control the sum over diagrams.

\subsection{Explicit edge kernels}\label{rt-edge-transfer}
\begin{figure}[htbp]
\centering
\begin{tikzpicture}[gp]
\foreach \c in {0,1,2}
  \draw[gp/sep] (-.30,1.08*\c)--(13.34,1.08*\c);
\foreach \i/\c in {0/1,1/0,2/1,3/2,4/1,5/0,6/1,7/0,8/1}
  \coordinate (v\i) at (1.63*\i,1.08*\c);
\draw[gp/step] (v0)--(v1)--(v2)--(v3)--(v4)--(v5)--(v6)--(v7)--(v8);
\foreach \i/\c in {0/1,1/0,2/1,3/2,4/1,5/0,6/1,7/0,8/1}{
  \node[gp/v] at (v\i) {$\c$};
}
\foreach \i/\c in {3/2,6/1} \node[gp/v,fill=gpSand,draw=gpOrange] at (v\i) {$\c$};
\foreach \i in {1,5,7} \node[below=3.3mm] at (v\i) {$fg$};
\foreach \i in {2,4} \node[below=3.3mm,fill=white] at (v\i) {$fg$};
\node[above=3.2mm,text=gpOrange] at (v3) {$z_1z_2fg$};
\node[above=3.2mm,text=gpOrange] at (v6) {$z_1z_2(fg)^2$};
\draw[gp/walk,gp/arrow] (.34,1.33)--(1.59,.52);
\draw[gp/walk,gp/arrow] (12.70,1.33)--(11.45,.52);
\node[anchor=west] at (-.32,1.82) {$\alpha=(1,0)$};
\node[anchor=east] at (13.36,1.82) {$\beta=(1,0)$};
\end{tikzpicture}
\caption{For $K=2$ each internal vertex contributes two corner factors. Multiplying the seven weights gives the contribution $(z_1z_2)^2(fg)^8$ to $\mathcal E_{11}$.}
\label{fig:color-path}
\end{figure}
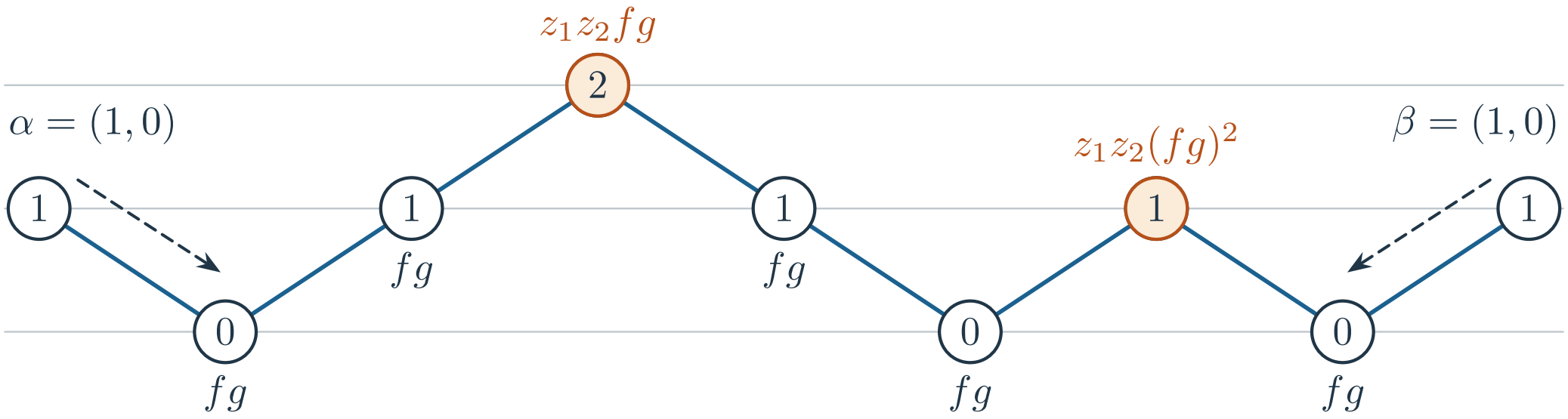

Write $f=G_K(z_1)$ and $g=G_K(z_2)$. Reversing a path or exchanging its sides gives $\mathcal E_{\alpha\beta}(z_1,z_2)=\mathcal E_{\beta\alpha}(z_1,z_2)=\mathcal E_{\alpha\beta}(z_2,z_1)$. The sign at an endpoint records the first step into the path. In Figure~\ref{fig:color-path}, the last step is $(0,1)$, so the condition read from the right is $(1,0)$. Write $c\pm$ for $(c,c\pm1)$ when both colors are allowed. We refer to $c+$ as a plus endpoint and to $c-$ as a minus endpoint. In a kernel subscript, a bare color $i$ denotes $i-$; in particular, $\mathcal E_{ij}=\mathcal E_{i-,j-}$. Set
\[ D_0=0,\qquad D_c=\sum_{a=0}^{c-1}f^{c-1-a}g^a=\frac{f^c-g^c}{f-g} \quad(1\le c\le K). \]

\begin{proposition}[Edge kernel]\label{prop:raney-open}
For $1\le i\le j\le K$,
\begin{align}
 \mathcal E_{ij}=\mathcal E_{ji} &=D_i\frac{z_1f^j-z_2g^j}{z_1-z_2}\label{eq:raney-open-kernel}\\
 &=f^jD_i+D_iD_j(\mathcal E_{11}-f).\label{eq:raney-open-split}
\end{align}
Both terms in \eqref{eq:raney-open-split} have nonnegative coefficients, and
\begin{equation}\label{eq:raney-open-divided} [z_1^pz_2^q](\mathcal E_{11}-f) =\one_{\{q\ge1\}}R_K(p+q,1),\qquad p,q\ge0. \end{equation}
\end{proposition}

\begin{proof}
For $\mathcal E_{11}$, start with a Fuss--Catalan tree with $K(p+q)$ edges rooted at color $0$. Insert a leaf of color $1$ at the root corner and another at the corner reached after $2Kp$ steps of the boundary walk. The path between the leaves is the chain. The two arcs of the original boundary have lengths $2Kp$ and $2Kq$ (Figure~\ref{fig:leaf-chain}). Conversely, remove the leaves and root the tree at the gap left by the first. Thus
\[ [z_1^pz_2^q]\mathcal E_{11}=R_K(p+q,1),\qquad \mathcal E_{11}=\frac{z_1f-z_2g}{z_1-z_2}. \]
The terms with $q=0$ sum to $f$, which proves \eqref{eq:raney-open-divided}.

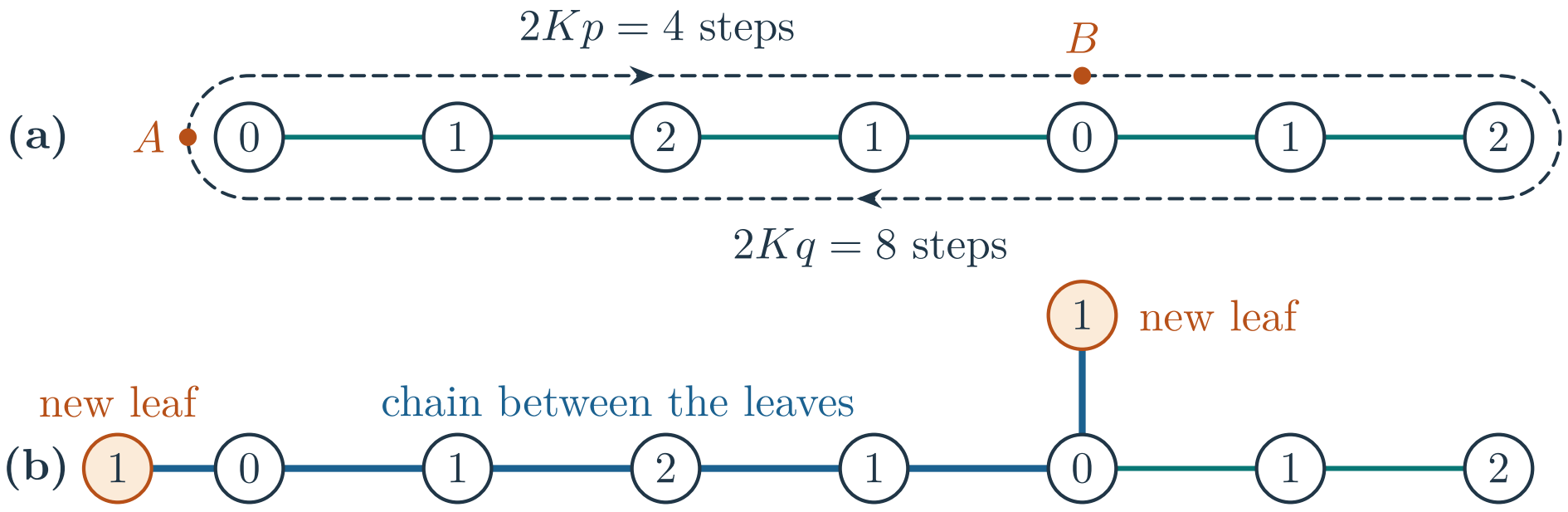
\begin{figure}[htbp]
\centering
\begin{tikzpicture}[gp]
\node[anchor=east] at (-1.38,0) {\textbf{(a)}};
\draw[gpTeal,line width=1.1pt] (0,0)--(9.96,0);
\foreach \i/\c in {0/0,1/1,2/2,3/1,4/0,5/1,6/2}
  \node[gp/v] at (1.66*\i,0) {$\c$};
\draw[gp/walk,gp/mid=.54] (-.49,0) arc[start angle=180,end angle=90,radius=.49cm]--(6.64,.49);
\draw[gp/walk,gp/mid=.64] (6.64,.49)--(9.96,.49) arc[start angle=90,end angle=-90,radius=.49cm]
  --(0,-.49) arc[start angle=-90,end angle=-180,radius=.49cm];
\fill[gpOrange] (-.49,0) circle (2pt) (6.64,.49) circle (2pt);
\node[text=gpOrange,left=1.3mm] at (-.49,0) {$A$};
\node[text=gpOrange,above=1.3mm] at (6.64,.49) {$B$};
\node at (3.25,.86) {$2Kp=4$ steps};
\node at (4.95,-.88) {$2Kq=8$ steps};
\begin{scope}[yshift=-2.64cm]
 \node[anchor=east] at (-1.38,0) {\textbf{(b)}};
 \draw[gp/step,line width=1.56pt] (-1.05,0)--(6.64,0)--(6.64,1.22);
 \draw[gpTeal,line width=1.14pt] (6.64,0)--(9.96,0);
 \foreach \i/\c in {0/0,1/1,2/2,3/1,4/0,5/1,6/2}
   \node[gp/v] at (1.66*\i,0) {$\c$};
 \foreach \x/\y in {-1.05/0,6.64/1.22}
   \node[gp/v,fill=gpSand,draw=gpOrange] at (\x,\y) {$1$};
 \node[text=gpOrange,above] at (-1.05,.36) {new leaf};
 \node[text=gpOrange,anchor=west] at (7.04,1.22) {new leaf};
 \node[text=gpBlue] at (2.94,.54) {chain between the leaves};
\end{scope}
\end{tikzpicture}
\caption{For $K=2$ the walk in (a) takes four steps from $A$ to $B$ and eight back, including the excursion to the right of $B$. In (b) the two new leaves determine a chain contributing to $[z_1z_2^2]\mathcal E_{11}$.}
\label{fig:leaf-chain}
\end{figure}

After one step a chain can end, continue in the same direction, or turn. Thus
\begin{align*}
 \mathcal E_{ij} &=fg\mathcal E_{i-1,j}+(fg)^i\mathcal E_{(i-1)+,j}, &&1\le i\le K,\\
 \mathcal E_{(i-1)+,j} &=\one_{\{i=j\}}+fg\mathcal E_{i+,j} +z_1z_2(fg)^{K-i+1}\mathcal E_{ij}, &&1\le i<K.
\end{align*}
Here $\mathcal E_{0j}=0$, and the indicator counts the single-edge chain. Use the first line at two consecutive indices to eliminate both kernels with a plus endpoint. Since $z_1z_2(fg)^{K+1}=(f-1)(g-1)$, we get
\begin{equation}\label{equ:recurrence} \mathcal E_{i+1,j} =(f+g)\mathcal E_{ij}-fg\mathcal E_{i-1,j} -(fg)^i\one_{\{i=j\}},\qquad 1\le i<K. \end{equation}
Since $D_1=1$ and $D_{i+1}=(f+g)D_i-fgD_{i-1}$, induction gives $\mathcal E_{ij}=D_i\mathcal E_{1j}$ for $i\le j$. For $j=1$, only the first step can have a nonzero indicator. By path reversal and the recurrence,
\[ \mathcal E_{1j}=\mathcal E_{j1} =D_j\mathcal E_{11}-fgD_{j-1} =\frac{z_1f^j-z_2g^j}{z_1-z_2}. \]
In the last step we used $fD_j-fgD_{j-1}=f^j$ and the same identity for $g$. This proves \eqref{eq:raney-open-kernel}. The identity $D_j\mathcal E_{11}-fgD_{j-1}=f^j+D_j(\mathcal E_{11}-f)$ gives \eqref{eq:raney-open-split}; its coefficients are nonnegative by the definition of $D_i$ and \eqref{eq:raney-open-divided}.
\end{proof}

For a plus endpoint $c+$, split at the first upper turn, of color $i>c$. The preceding monotone vertices and this turn have total weight $z_1z_2(fg)^{K-c}$. A path with no upper turn can end at $d-$ only when $d>c$. Thus
\begin{align}
 \mathcal E_{c+,d} &=\one_{\{d>c\}}(fg)^{d-c-1} +z_1z_2(fg)^{K-c}\sum_{i=c+1}^{K}\mathcal E_{id}, \label{eq:edge-one-increasing}\\
 \mathcal E_{c+,d+} &=z_1z_2(fg)^{K-c}\sum_{i=c+1}^{K}\mathcal E_{d+,i}. \label{eq:edge-two-increasing}
\end{align}
The second line reads the remaining path from the other end.

We define the \emph{endpoint factors} $D_\alpha$ for both signs by
\begin{equation}\label{eq:edge-end-factors} D_{c-}=D_c\quad(1\le c\le K),\qquad D_{c+}=z_1z_2(fg)^{K-c}\sum_{i=c+1}^{K}D_i \quad(0\le c<K). \end{equation}
The singular parts are
\begin{equation}\label{eq:edge-singular-parts} \mathcal E^{\rm sing}_{\alpha\beta} =D_\alpha D_\beta(\mathcal E_{11}-f). \end{equation}
Define the regular parts by
\begin{equation}\label{eq:edge-regular-parts} \begin{aligned}
 \mathcal E^{\rm reg}_{c-,d-} &=f^{\max(c,d)}D_{\min(c,d)},\\[3pt]
 \mathcal E^{\rm reg}_{c+,d-} &=\begin{cases}
 (fg)^{d-c-1},&d>c,\\
 0,&d\le c,
 \end{cases} +z_1z_2(fg)^{K-c}\sum_{i=c+1}^{K}f^{\max(i,d)}D_{\min(i,d)},\\[3pt]
 \mathcal E^{\rm reg}_{c-,d+} &=\mathcal E^{\rm reg}_{d+,c-},\\[3pt]
 \mathcal E^{\rm reg}_{c+,d+} &=z_1z_2\sum_{i=\max(c,d)+1}^{K}(fg)^{K-c-d+i-1} +(z_1z_2)^2(fg)^{2K-c-d} \sum_{\substack{c<i\le K\\d<j\le K}}f^{\max(i,j)}D_{\min(i,j)}.
\end{aligned} \end{equation}
Here the endpoint colors are in their allowed ranges, and empty sums are zero. Substituting \eqref{eq:raney-open-split} into \eqref{eq:edge-one-increasing}--\eqref{eq:edge-two-increasing} gives
\[ \mathcal E_{\alpha\beta} =\mathcal E^{\rm reg}_{\alpha\beta} +\mathcal E^{\rm sing}_{\alpha\beta}. \]
Every regular part and endpoint factor is a polynomial in $z_1,z_2,f,g$ with nonnegative coefficients. The singular parts have nonnegative coefficients by \eqref{eq:raney-open-divided}.

\subsection{Raney numbers and their convolution}\label{sec:scalar-coefficients}
The singular part of each edge kernel is a polynomial times $\mathcal E_{11}-f$. We first estimate the Raney numbers in \eqref{eq:raney-open-divided} and then convolve them with the coefficients of the polynomial.

Write $\tau=1+1/K$. In terms of $y=G_K(z)-1$, the tree equation reads $z=y/(1+y)^{K+1}$. The right side increases from $0$ to $\lambda_K^{-1}$ as $y$ increases from $0$ to $1/K$. Since \eqref{eq:raney} gives the radius of convergence $\lambda_K^{-1}$, monotone convergence yields $G_K(\lambda_K^{-1})=\tau$.

\begin{lemma}[Uniform estimates for Raney numbers]\label{lem:uniform-raney}
For every fixed $c_0>0$, uniformly in $K\ge1$ and $1\le d\le c_0(K+1)$,
\begin{equation}\label{eq:raney-uniform-asym} \tau^{-d}\lambda_K^{-m} R_K(m,d) =\frac{d}{\sqrt{2\pi K(K+1)}\,m^{3/2}} \bigl(1+O_{c_0}(m^{-1})\bigr),\qquad m\to\infty. \end{equation}
For every $m\ge1$, the left side is at most $C_{c_0}dK^{-1}(m+1)^{-3/2}$. At $m=0$, it equals $\tau^{-d}$; for $d=0$, $R_K(m,0)=\one_{\{m=0\}}$.

For a marked corner, let $t\in\{0,1\}$ and $1\le d\le K$. For every $m\ge0$,
\begin{equation}\label{eq:marked-bound} \lambda_K^{-m}[z^m]z\partial_z(z^tG_K^d) \le C\lambda_K^{-t}\tau^d \left(t\one_{\{m=1\}}+\frac dK(m+1)^{-1/2}\right). \end{equation}
Uniformly in $K,t,d$ as $m\to\infty$,
\begin{equation}\label{eq:marked-asym} \lambda_K^{-m}[z^m]z\partial_z(z^tG_K^d) =\frac{d\lambda_K^{-t}\tau^d}{\sqrt{2\pi K(K+1)}} m^{-1/2}(1+O(m^{-1})). \end{equation}
\end{lemma}

\begin{proof}
For $m,d\ge1$, formula \eqref{eq:raney} gives
\[ \tau^{-d}\lambda_K^{-m} R_K(m,d) =\frac{d}{(K+1)m+d}\, \lambda_K^{-m}\binom{(K+1)m}{m} \prod_{j=1}^d \frac{1+j/((K+1)m)}{1+j/(Km)}. \]
The product is at most one, and the absolute value of its logarithm is at most $\frac{d(d+1)}{2K(K+1)m}=O_{c_0}(m^{-1})$. Robbins's Stirling bounds~\cite[equations~(1)--(2)]{Robbins55} give, uniformly in $K$,
\begin{equation}\label{eq:binomial-stirling-uniform} \lambda_K^{-m}\binom{(K+1)m}{m} =\sqrt{\frac{\tau}{2\pi m}}\bigl(1+O(m^{-1})\bigr). \end{equation}
This proves \eqref{eq:raney-uniform-asym} and the bound for every $m\ge1$.

For a marked corner, $[z^m]z\partial_z(z^tG_K^d)=mR_K(m-t,d)$. For $m>t$, the first part with $c_0=1$ gives \eqref{eq:marked-bound} and \eqref{eq:marked-asym}. The normalized coefficient is $\lambda_K^{-1}$ when $m=t=1$ and vanishes when $m=0$.
\end{proof}

\begin{lemma}\label{lem:scalar-convolution}
Fix $0<c_0<\infty$. Let $A$ be a nonzero polynomial in $z_1,z_2,f,g$ with nonnegative coefficients. Suppose each monomial $z_1^a z_2^b f^\mu g^\nu$ satisfies $0\le a,b\le c_0$ and $0\le\mu,\nu\le c_0(K+1)$. Write $A(\lambda_K^{-1},\lambda_K^{-1})$ for its value at $z_1=z_2=\lambda_K^{-1}$ and $f=g=\tau$. For $p,q\ge0$ and $n=p+q$,
\begin{align}
 \frac{\lambda_K^{-n}[z_1^pz_2^q]A}{A(\lambda_K^{-1},\lambda_K^{-1})} &\le C(p+1)^{-3/2}(q+1)^{-3/2},\label{eq:scalar-product}\\
 \frac{\lambda_K^{-n}[z_1^pz_2^q]\bigl(A(\mathcal E_{11}-f)\bigr)} {A(\lambda_K^{-1},\lambda_K^{-1})} &\le\frac{C}{K(n+1)^{3/2}}.\label{eq:scalar-bound}
\end{align}
The constant $C$ depends only on $c_0$. As $\min(p,q)\to\infty$, uniformly in $A,K$,
\begin{equation}\label{eq:scalar-asym} [z_1^pz_2^q]\bigl(A(\mathcal E_{11}-f)\bigr) =A(\lambda_K^{-1},\lambda_K^{-1})R_K(p+q,1)(1+o(1)). \end{equation}
\end{lemma}

\begin{proof}
Set $a_{ij}=\lambda_K^{-(i+j)}[z_1^iz_2^j]A/A(\lambda_K^{-1},\lambda_K^{-1})$, so these coefficients sum to one. For a monomial we have a product of two normalized Raney numbers with bounded shifts. Hence Lemma~\ref{lem:uniform-raney} gives $a_{ij}\le C(i+1)^{-3/2}(j+1)^{-3/2}$. Taking convex combinations gives \eqref{eq:scalar-product} for the whole polynomial.

Set $r_\ell=\lambda_K^{-\ell} R_K(\ell,1)$. By \eqref{eq:raney-open-divided}, the normalized coefficient in \eqref{eq:scalar-bound} is
\[ \sum_{i=0}^p\sum_{j=0}^{q-1}a_{ij}r_{n-i-j}, \]
where $n-i-j\ge1$. For positive indices we have $r_\ell\le CK^{-1}(\ell+1)^{-3/2}$. Applying the inequality
\[ \sum_{j=0}^m(j+1)^{-3/2}(m-j+1)^{-3/2} \le C(m+1)^{-3/2} \]
twice gives \eqref{eq:scalar-bound}. First sum at fixed $i+j$ and then convolve with $r_\ell$. The inequality follows by splitting the sum at $m/2$.

Divide the convolution by $r_n$. On the range $i+j\le n/2$, \eqref{eq:raney-uniform-asym} and the coefficient bound give
\[ \frac{r_{n-i-j}}{r_n}=1+O\!\left(\frac{i+j+1}{n}\right), \qquad \sum_{i+j\le n/2}(i+j+1)a_{ij}=O(\sqrt n). \]
By \eqref{eq:scalar-product}, the normalized coefficients with $i+j>n/2$, $i>p$ or $j\ge q$ have total mass tending to zero uniformly as $\min(p,q)\to\infty$. The second estimate shows that the error in the first tends to zero after summation. Hence the contribution from $i+j\le n/2$ tends to one.

Either $j>n/4$ or $i>n/4$ in the remaining sum. If $j>n/4$, then $a_{ij}\le C(i+1)^{-3/2}n^{-3/2}$ and $n-i-j\ge p-i+1$. After division by $r_n$, the bounds on $r_\ell$ give at most
\[ C\sum_{i=0}^p(i+1)^{-3/2}(p-i+1)^{-1/2} \le C(p+1)^{-1/2}. \]
Here we summed the tail of $(\ell+1)^{-3/2}$ and split the sum over $i$ at $p/2$. The terms with $i>n/4$ contribute $O((q+1)^{-1/2})$ by the same argument, since $n-i-j\ge q-j$. This proves \eqref{eq:scalar-asym}.
\end{proof}

\subsection{Endpoint factors and coefficient estimates}\label{subsec:aggregated-endpoints}
Set $h_\alpha=\tau D_\alpha(\lambda_K^{-1},\lambda_K^{-1})$. Substitution in \eqref{eq:edge-end-factors} gives
\begin{equation}\label{eq:agg-h-explicit} h_{c-}=c\tau^c,\qquad h_{c+}=\frac{K-c}{K}\tau^{-c-1}. \end{equation}
For the second identity, use $\lambda_K^{-1}\tau^K=1/(K+1)$ and $\sum_{i=c+1}^K i\tau^i=K(K-c)\tau^{c+1}$.

\begin{lemma}[Uniform estimates for the edge kernel]\label{lem:aggregated-edge-estimates}
For all endpoint conditions $\alpha,\beta$ and integers $p,q\ge0$,
\begin{equation}\label{eq:agg-sing-bound} \lambda_K^{-(p+q)}[z_1^pz_2^q]\mathcal E^{\rm sing}_{\alpha\beta} \le\frac{Ch_\alpha h_\beta}{K(p+q+1)^{3/2}}. \end{equation}
For the regular part,
\begin{equation}\label{eq:agg-reg-bound} \lambda_K^{-(p+q)}[z_1^pz_2^q]\mathcal E^{\rm reg}_{\alpha\beta} \le\frac{C}{(p+1)^{3/2}(q+1)^{3/2}} \begin{cases}
 K^{-1},&(\alpha,\beta)=(c+,d+),\\
 1,&(\alpha,\beta)=(c+,d-)\text{ or }(c-,d+),\\
 K,&(\alpha,\beta)=(c-,d-).
 \end{cases} \end{equation}
Moreover, $h_{c+}\le1$ and $h_{c-}\le\mathrm e K$. Uniformly as $\min(p,q)\to\infty$,
\begin{equation}\label{eq:agg-sing-asymptotic} \lambda_K^{-(p+q)}[z_1^pz_2^q]\mathcal E^{\rm sing}_{\alpha\beta} =h_\alpha h_\beta \frac{\sqrt K}{\sqrt{2\pi}(K+1)^{3/2}} (p+q)^{-3/2}(1+o(1)). \end{equation}
The constants are uniform in $K$ and the endpoint conditions. These statements also apply if we multiply by at most one unmarked corner factor in each variable. Each such corner adds a factor $C_\sigma(\lambda_K^{-1})$ on the right.
\end{lemma}

\begin{proof}
In $D_\alpha D_\beta$, the $z_1,z_2$ exponents are bounded and the $f,g$ exponents are $O(K)$. Its value at $(\lambda_K^{-1},\lambda_K^{-1})$ is $h_\alpha h_\beta/\tau^2$. The bound for the singular part follows from \eqref{eq:scalar-bound}. In \eqref{eq:scalar-asym}, use
\[ \tau^{-2}\lambda_K^{-n}R_K(n,1) =\frac{\sqrt K}{\sqrt{2\pi}(K+1)^{3/2}n^{3/2}} (1+O(n^{-1})) \]
to obtain the stated asymptotic.

The regular parts in \eqref{eq:edge-regular-parts} satisfy the same exponent bounds. By \eqref{eq:scalar-product}, we need only bound their values at $(\lambda_K^{-1},\lambda_K^{-1})$. There $D_c=c\tau^{c-1}=O(K)$, $\tau^K\le\mathrm e$ and $\lambda_K^{-1}\le K^{-1}$. Thus two minus endpoints give $O(K)$. For opposite endpoint signs, the monotone term is $O(1)$, and the prefactor times the sum is $O(K^{-2})\,O(K^2)=O(1)$. For two plus endpoints, the single sum has at most $K$ terms of size $O(K^{-2})$ and the double sum at most $K^2$ terms of size $O(K^{-3})$, including the prefactors. Both sums are $O(K^{-1})$. This proves \eqref{eq:agg-reg-bound}. The bounds on $h_\alpha$ follow from \eqref{eq:agg-h-explicit}.

An unmarked corner factor raises the corresponding $z$-degree by at most one and the tree exponent by at most $K$. Lemma~\ref{lem:scalar-convolution} still applies, with a factor $C_\sigma(\lambda_K^{-1})$ in the value at $(\lambda_K^{-1},\lambda_K^{-1})$.
\end{proof}

\FloatBarrier
\section{Limits and bounds for diagram functions}\label{sec:sec5}
Fix $(\Gamma,\zeta)\in\mathcal D_{s,h}$ and write $e=|E(\Gamma)|$ and $p=\sum_r n_r$. We sum first over the endpoint assignments and then over the ways to divide each face length among its sides and its mark. This gives the limit for a fixed diagram and a bound summable over all diagrams.

\subsection{The leading color sum and a uniform bound}\label{subsec:two-state-color-sum}
In \eqref{eq:agg-sing-asymptotic}, each endpoint condition $\alpha$ contributes a factor $h_\alpha$ to the leading term. We can therefore sum over endpoint assignments one vertex at a time.

\begin{lemma}[Color sum for a typical diagram]\label{lem:agg-color-identity}
For $(\Gamma,\zeta)\in\mathcal D_s^*$,
\begin{equation}\label{eq:agg-critical-color-sum} \sum_{\mathfrak a\in\mathcal A_K(\Gamma)} \left(\prod_{r=1}^s d_{\zeta_r}\right) \left(\prod_\sigma C_\sigma(\lambda_K^{-1})\right) \prod_{u\text{ a half-edge of }\Gamma}h_{\alpha_u} =\left(\frac{(K+1)^2}{2}\right)^{|V(\Gamma)|}. \end{equation}
\end{lemma}

\begin{figure}[htbp]
\centering
\begin{tikzpicture}[gp]
\draw[gp/sep] (0,-2.34)--(0,2.22);
\begin{scope}[xshift=-3.63cm]
 \node at (0,2.08) {\textbf{(a)}\enspace Unmarked vertex of degree three};
 \foreach \a in {0,120,240} \draw[gp/band] (0,0)--(\a:1.85);
 \node[gp/v,fill=gpPale,minimum size=7mm] at (0,0) {$c$};
 \foreach \a in {60,180,300}{
   \draw[gpTeal,line width=1.25pt] (\a-38:.54) arc[start angle=\a-38,end angle=\a+38,radius=.54cm];
   \node[text=gpTeal] at (\a:1) {$B_c$};
 }
 \node at (0,-2.11) {$\Tr B_c^3$};
\end{scope}
\begin{scope}[xshift=3.63cm]
 \node at (0,2.08) {\textbf{(b)}\enspace Marked vertex of degree two};
 \draw[gp/band] (-1.89,0)--(1.89,0);
 \node[gp/v,fill=gpPale,minimum size=7mm] at (0,0) {$c$};
 \draw[gpTeal,line width=1.25pt] (202:.54) arc[start angle=202,end angle=338,radius=.54cm];
 \draw[gpOrange,line width=1.25pt] (22:.54) arc[start angle=22,end angle=158,radius=.54cm];
 \node[gp/mark] at (0,.77) {$\star$};
 \node[text=gpOrange] at (0,1.26) {$B_c^2$};
 \node[text=gpTeal] at (0,-1) {$B_c$};
 \node at (0,-2.11) {$\Tr(B_c^2 B_c)$};
\end{scope}
\end{tikzpicture}
\caption{Summing over the endpoint signs in cyclic order gives the same trace in both cases. At the marked corner, $B_c^2$ replaces $B_c$ by \eqref{eq:agg-marked-square}.}
\label{fig:vertex-matrix}
\end{figure}
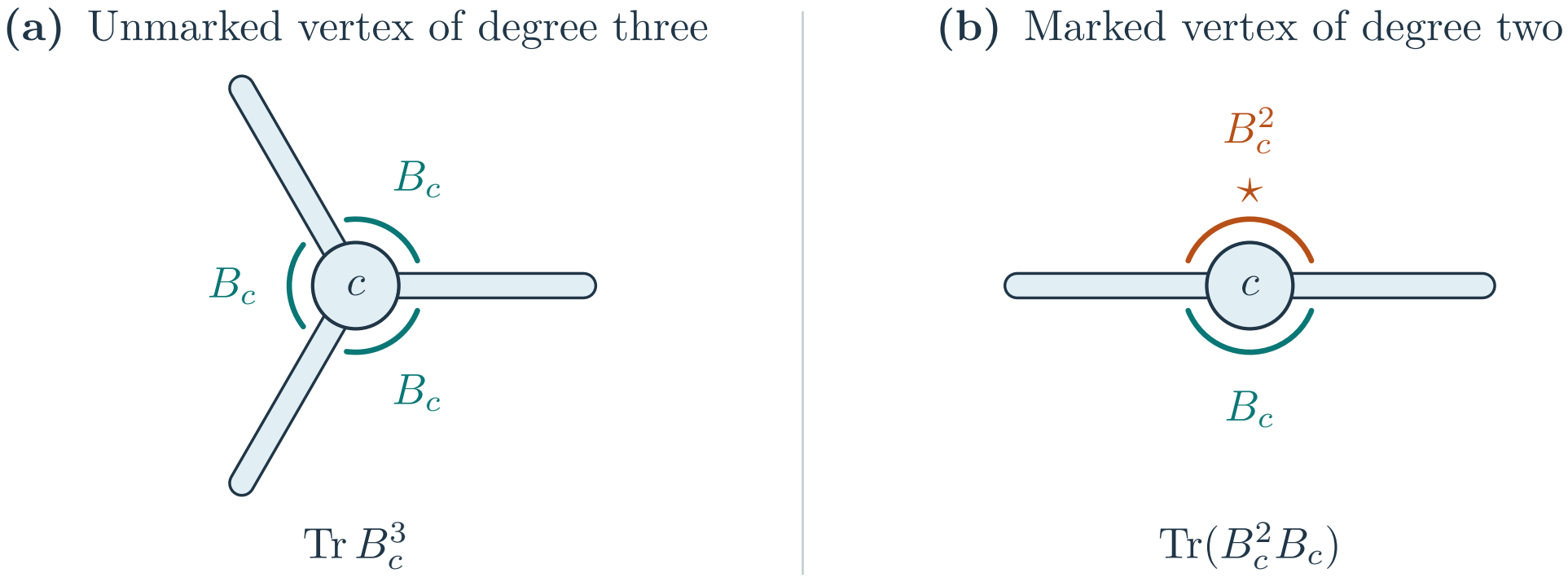

\begin{proof}
At a vertex of color $c$, give a factor $\sqrt{h_\alpha}$ to each of the two corners next to endpoint $\alpha$. A corner between endpoints $\alpha,\beta$ now has weight $\sqrt{h_\alpha h_\beta}C_\sigma(\lambda_K^{-1})$. By \eqref{eq:corner-full} and \eqref{eq:agg-h-explicit}, these weights are the entries of
\begin{equation}\label{eq:agg-B} B_c=\frac1K\begin{pmatrix}
 c&\sqrt{(K+1)c(K-c)}\\
 \sqrt{(K+1)c(K-c)}&K-c
 \end{pmatrix}, \end{equation}
with rows and columns indexed by the endpoint signs $(-,+)$. At $c=0,K$, the forbidden sign gives a zero row and column. For a marked corner $\sigma$ with signs $\epsilon,\eta$, the extra factor $d_\sigma$ amounts to squaring the matrix,
\begin{equation}\label{eq:agg-marked-square} d_\sigma(B_c)_{\epsilon,\eta}=(B_c^2)_{\epsilon,\eta}. \end{equation}
Indeed, squaring $B_c$ multiplies its diagonal entries by $K-c+1$ and $c+1$ and leaves its off-diagonal entries unchanged. These are the three values of $d_\sigma$ in \eqref{eq:corner-full}.

Summing over the signs in cyclic order gives $\Tr B_c^3$ at an unmarked vertex of degree three and $\Tr(B_c^2B_c)$ at a degree-two vertex with one mark. By Lemma~\ref{lem:diagram-size}, these are the only two cases for a typical diagram (see Figure~\ref{fig:vertex-matrix}). Since $\Tr B_c=1$ and $\det B_c=-c(K-c)/K$, both contribute
\[ \sum_{c=0}^K\Tr B_c^3 =\sum_{c=0}^K\left(1+\frac{3c(K-c)}K\right) =\frac{(K+1)^2}{2}. \]
The choices at distinct vertices are independent, so their contributions multiply.
\end{proof}

For the uniform bound, expand the edge kernels in \eqref{rt-graph-series} into regular and singular parts. Fix the set $J\subseteq E(\Gamma)$ of edges where the regular part is chosen. Call these edges and their sides regular, and the others singular. All terms are nonnegative.

Assign each unmarked corner to the side following it along its directed face. Let $m_{b,i}$ count the color-$K$ corners on side $i$ of edge $b$, including those contributed by the unmarked corner factor assigned to that side, if any. Let $q_r$ count the color-$K$ corners contributed by the marked corner factor on face $r$. We call $m_{b,i}$ the length of the side and $q_r$ the length at the mark. If side $i$ of $b$ belongs to face $r_i(b)$, then
\begin{equation}\label{eq:ft-face-constraints} q_r+\sum_{b,i:\,r_i(b)=r}m_{b,i}=n_r, \qquad m_{b,i},q_r\ge0,\qquad 1\le r\le s. \end{equation}

\begin{lemma}[Uniform bound for the color sum]\label{lem:agg-uniform-colors}
The contribution to $\lambda_K^{-p}F_{K,\Gamma,\zeta}(\boldsymbol n)$ with regular parts on $J$ and singular parts elsewhere is at most
\begin{equation}\label{eq:agg-global-bound} \begin{aligned}
 C_s^e K^h\sum_{\eqref{eq:ft-face-constraints}} &\prod_{r=1}^s(q_r+1)^{-1/2} \prod_{b\notin J}(m_{b,1}+m_{b,2}+1)^{-3/2}\\
 &\times\prod_{b\in J}(m_{b,1}+1)^{-3/2}(m_{b,2}+1)^{-3/2}.
\end{aligned} \end{equation}
The same bound holds when both the contribution and the sum are restricted to any set of allocations in \eqref{eq:ft-face-constraints}. The constant $C_s$ is independent of $K$ and the diagram.
\end{lemma}

\begin{proof}
Fix an allocation in \eqref{eq:ft-face-constraints} and an endpoint assignment. After we remove the length factors in \eqref{eq:agg-global-bound}, Lemma~\ref{lem:aggregated-edge-estimates} and \eqref{eq:marked-bound} bound the remaining weights by $C/K$ per edge, $K$ per minus endpoint, and $C C_\sigma(\lambda_K^{-1})$ per corner. A monotone marked corner has $t=0,d=1$, so it gives an extra factor $K^{-1}$.

At a vertex of degree $d$, every corner between two minus endpoints is an upper turn. Its weight is at most $\lambda_K^{-1}\tau^K=1/(K+1)\le 1/K$, which cancels one endpoint factor. If all signs agree, every factor of $K$ cancels. Otherwise each run of minus signs in cyclic order leaves one factor uncanceled. Each run is followed by a plus sign, so there are at most $\lfloor d/2\rfloor$ runs. The other corner weights are at most $\tau^K\le\mathrm e$. For $d\ge3$, the sum over the $2^d$ sign patterns and $K+1$ colors is therefore at most $C^d K^{d-1}$, since $K+1\le2K$ and $\lfloor d/2\rfloor\le d-2$.

For $d=2$, at least one corner is marked. We need only consider the case of opposite signs. Both corners are then monotone, so the extra factor $K^{-1}$ at a mark cancels the remaining endpoint factor. This gives the same bound for the vertex.

Multiplying the bounds over all vertices and edges gives the factor
\[ K^{\sum_v(\deg(v)-1)-e}=K^{e-|V(\Gamma)|}=K^h. \]
Since $\sum_v\deg(v)=2e$ and each side has at most one assigned corner, the constants contribute at most $C_s^e$. We may sum this estimate over any set of allocations.
\end{proof}

\subsection{The limit for a fixed diagram}\label{sec:ft-fixed}
We first estimate the sum over the length allocations in \eqref{eq:ft-face-constraints}. For a fixed diagram, we use the same estimates near the boundary of the limiting integral.

\subsubsection{Face convolutions}
To sum over the faces separately, we use the inequality
\begin{equation}\label{eq:ft-split-side} (m_1+m_2+1)^{-3/2} \le(m_1+1)^{-3/4}(m_2+1)^{-3/4}, \qquad m_1,m_2\ge0. \end{equation}
In the sum for each face, the exponent is $-3/4$ for a singular side, $-3/2$ for a regular side, and $-1/2$ for the mark.

\begin{lemma}[Face convolution]\label{lem:ft-convolution}
Let $d$ be the number of sides, $\ell$ the number of singular sides, and $\beta=1/2+\ell/4$. For every integer $n\ge0$,
\begin{equation}\label{eq:ft-convolution-exact} \sum_{q+x_1+\cdots+x_d=n}(q+1)^{-1/2} \prod_{i=1}^{\ell}(x_i+1)^{-3/4} \prod_{i=\ell+1}^d(x_i+1)^{-3/2} \le C^{d+1}\binom{n+\beta-1}{n}, \end{equation}
where the lengths $q,x_1,\ldots,x_d$ are nonnegative integers and $\binom{n+\beta-1}{n}=\Gamma(n+\beta)/(\Gamma(\beta)\Gamma(n+1))$. For fixed $\beta$, this binomial coefficient is $O_\beta((n+1)^{\beta-1})$.
\end{lemma}

\begin{proof}
Convolving a regular side with the mark and splitting at $j=n/2$ gives
\[ \sum_{j=0}^n(j+1)^{-3/2}(n-j+1)^{-1/2} \le C(n+1)^{-1/2}. \]
Iterating removes all regular sides at a cost $C^{d-\ell}$. For $a=1/2$ or $1/4$, the gamma ratio estimate~\cite[Eq.~(5.11.12)]{DLMF} gives $(n+1)^{a-1}\le C\binom{n+a-1}{n}$. The remaining convolutions follow from Vandermonde's identity~\cite[Eq.~(15.4.24)]{DLMF}
\[ \sum_{j=0}^n\binom{j+a-1}{j}\binom{n-j+b-1}{n-j} =\binom{n+a+b-1}{n},\qquad a,b>0. \]
The parameters add to $1/2+\ell/4$.
\end{proof}

\subsubsection{The limiting integral}
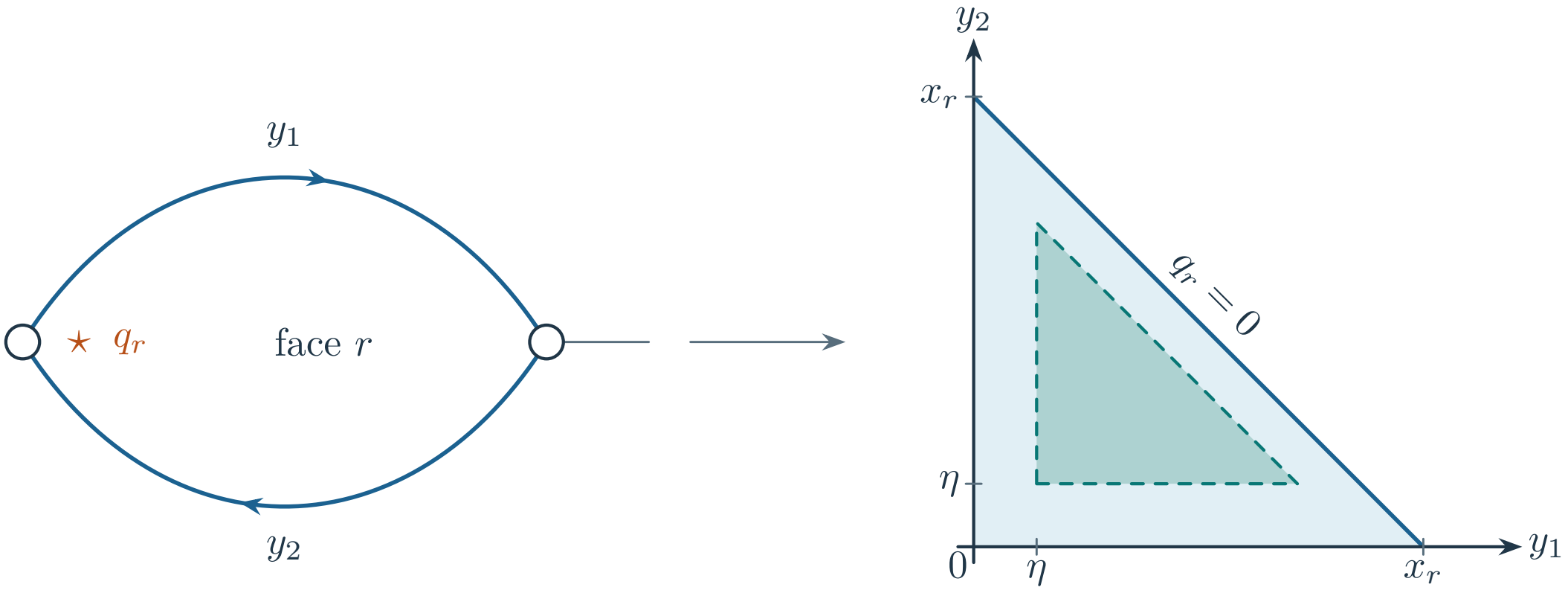
\begin{figure}[htbp]
\centering
\begin{tikzpicture}[gp]
\begin{scope}[xshift=2.55cm,yshift=1.93cm]
  \draw[gp/step,gp/mid] (-2.33,0) .. controls (-1.1,1.95) and (1.1,1.95) .. (2.33,0);
  \draw[gp/step,gp/mid] (2.33,0) .. controls (1.1,-1.95) and (-1.1,-1.95) .. (-2.33,0);
  \draw[gp/thin] (2.33,0)--(3.24,0);
  \foreach \x in {-2.33,2.33} \node[gp/dot,minimum size=3mm] at (\x,0) {};
  \node[gp/mark] at (-1.83,0) {$\star$};
  \node[text=gpOrange] at (-1.37,0) {$q_r$};
  \node at (.35,0) {face $r$};
  \node at (0,1.84) {$y_1$};
  \node at (0,-1.84) {$y_2$};
\end{scope}
\draw[gp/thin,gp/arrow] (6.16,1.93)--(7.54,1.93);
\begin{scope}[xshift=8.68cm,yshift=.11cm]
 \path[fill=gpPale] (0,0)--(4,0)--(0,4)--cycle;
 \draw[gp/step] (4,0)--(0,4);
 \draw[gp/arrow] (-.14,0)--(4.88,0) node[right] {$y_1$};
 \draw[gp/arrow] (0,-.14)--(0,4.52) node[above] {$y_2$};
 \draw[gpTeal,dashed,fill=gpTeal!33] (.56,.56)--(2.88,.56)--(.56,2.88)--cycle;
 \node[below left] at (0,0) {$0$};
 \foreach \u/\sym in {.56/\eta,4/x_r}{
   \draw[gp/thin] (\u,.07)--(\u,-.07) node[below] {$\sym$};
   \draw[gp/thin] (.07,\u)--(-.07,\u) node[left] {$\sym$};
 }
 \node[rotate=-45,above=1mm] at (2,2) {$q_r=0$};
\end{scope}
\end{tikzpicture}
\caption{For a face with two sides of lengths $y_1,y_2$, the mark accounts for $q_r=x_r-y_1-y_2$. The darker triangle is the region where $y_1,y_2,q_r$ are all at least $\eta$.}
\label{fig:ft-polytope}
\end{figure}

Let $\boldsymbol x\in(0,\infty)^s$ be the rescaled face lengths, and let $y_{b,i}$ be the side lengths. Within the integral, write $q_r=x_r-\sum_{b,i:\,r_i(b)=r}y_{b,i}$ for the length at the mark. Set
\begin{equation}\label{eq:ft-graph-integral} I_\Gamma(\boldsymbol x) =\frac1{(4\pi)^s} \int_{\substack{y_{b,i}>0\ \text{for all }b,i\\q_r>0\ \text{for all }r}} \prod_{r=1}^sq_r^{-1/2} \prod_{b\in E(\Gamma)}(y_{b,1}+y_{b,2})^{-3/2}\,d\boldsymbol y. \end{equation}
The domain is a product of simplices, one for each face (Figure~\ref{fig:ft-polytope}).

\begin{lemma}[Riemann sum and boundary estimates]\label{lem:ft-side-limit}
For a fixed diagram, the integral \eqref{eq:ft-graph-integral} is finite and continuous on $(0,\infty)^s$. As $a\to\infty$, uniformly for $\boldsymbol n/a$ in a compact set $U\subset(0,\infty)^s$,
\begin{equation}\label{eq:ft-riemann} a^{-(e-s)/2}\sum_{\eqref{eq:ft-face-constraints}} \prod_{r=1}^s(q_r+1)^{-1/2} \prod_{b\in E(\Gamma)}(m_{b,1}+m_{b,2}+1)^{-3/2} =(4\pi)^sI_\Gamma(\boldsymbol n/a)+o(1). \end{equation}
For all sufficiently small $\eta>0$ depending only on $U$, the part of the normalized sum with some $m_{b,i}\le\eta a$ or $q_r\le\eta a$ is at most
\begin{equation}\label{eq:ft-discrete-boundary} C_{\Gamma,U}(\eta+a^{-1})^{1/4}. \end{equation}
The part of the integral with some $y_{b,i}\le\eta$ or $q_r\le\eta$ is at most $C_{\Gamma,U}\eta^{1/4}$.
\end{lemma}

\begin{proof}
\emph{Small lengths.} By \eqref{eq:ft-split-side}, we can sum over the faces separately. On face $r$ the convolution parameter is $\beta_r=1/2+d_r/4$, where $d_r$ is the number of sides. Lemma~\ref{lem:ft-convolution} bounds the sum on this face by $C_{\Gamma,U}a^{\beta_r-1}$, and
\[ \sum_r(\beta_r-1)=\frac{e-s}{2}. \]
Fix one length on this face at $j\le\eta a$. Write its exponent as $\alpha-1$, where $\alpha=1/4$ for a side and $1/2$ for the mark. Each face has at least one side in addition to its mark, so $\beta_r-\alpha>0$. For sufficiently small $\eta$, we have $n_r-j\asymp_U a$. Applying the convolution bound to the other lengths and then summing over $j$ gives
\[ C_\Gamma\sum_{j\le\eta a}(j+1)^{\alpha-1}(n_r-j+1)^{\beta_r-\alpha-1} \le C_{\Gamma,U}a^{\beta_r-1}(\eta+a^{-1})^\alpha. \]
On the other faces we use the unrestricted bound. Summing over the $2e+s$ possible choices of the small length proves \eqref{eq:ft-discrete-boundary}.

The inequality $(y_1+y_2)^{-3/2}\le y_1^{-3/4}y_2^{-3/4}$ bounds the integral by a product of Dirichlet integrals, one for each face, with parameters $1/4$ for the sides and $1/2$ for the mark. Restricting one length to $(0,\eta)$ gives the same upper bound with the factor $\eta^\alpha$. After rescaling each face to the unit simplex, we obtain an integrable majorant independent of $\boldsymbol x\in U$. Continuity follows by dominated convergence.

\emph{The remaining lengths.} Put $y_{b,i}=m_{b,i}/a$. The $2e$ side lengths determine the lengths at the marks. Collecting the powers of $a$ gives the volume of a mesh cell, $a^{-(e-s)/2}a^{-s/2}a^{-3e/2}=a^{-2e}$. For rescaled lengths at least $\eta$, uniform continuity lets us drop the shifts by $1/a$ with a uniformly vanishing error. The polytopes lie in a common bounded set and have a fixed number of faces. Thus the Riemann sums converge uniformly on $U$. Letting $a\to\infty$ and then $\eta\downarrow0$ proves \eqref{eq:ft-riemann}.
\end{proof}

\subsubsection{The fixed-diagram limit}
By \eqref{eq:normalization},
\begin{equation}\label{eq:ft-scale-identity} Kc_K^{3/2}=\sqrt{\tau/2}\in[1/\sqrt{2},1]. \end{equation}
Thus $c_K N^{2/3}\asymp(N/K)^{2/3}$, which tends to infinity exactly when $K=o(N)$.

\begin{theorem}[Limit for a fixed diagram]\label{thm:ft-fixed-limit}
Fix $(\Gamma,\zeta)\in\mathcal{D}_{s,h}$. If $K=o(N)$, then uniformly for $\boldsymbol n/(c_K N^{2/3})$ in any compact subset of $(0,\infty)^s$,
\begin{equation}\label{eq:ft-fixed-limit} N^{-h}\lambda_K^{-p} F_{K,\Gamma,\zeta}(\boldsymbol n) =\one_{\{e=3h+s\}} \frac{I_\Gamma(\boldsymbol n/(c_K N^{2/3}))}{(16\pi^{3/2})^h} +o(1). \end{equation}
\end{theorem}

\begin{proof}
Fix a compact set $U\subset(0,\infty)^s$ containing $\boldsymbol n/(c_K N^{2/3})$.

\emph{Lower-order terms.} Fix the set $J$ of regular edges. For a face $r$ with $\ell_r$ singular sides, \eqref{eq:ft-split-side} and Lemma~\ref{lem:ft-convolution} give the bound $O_{\Gamma,U}((c_K N^{2/3})^{\ell_r/4-1/2})$ for the sum on that face. Since $\sum_r\ell_r=2(e-|J|)$, \eqref{eq:agg-global-bound} and \eqref{eq:ft-scale-identity} bound the normalized contribution by
\begin{equation}\label{eq:ft-defect-bound} C_{\Gamma,U}\left(\frac{K}{N}\right)^h (c_K N^{2/3})^{(e-|J|-s)/2} \le C_{\Gamma,U}(c_K N^{2/3})^{-(3h+s-e+|J|)/2}. \end{equation}
This bound tends to zero unless $e=3h+s$ and $J=\varnothing$. In the remaining case we have $|V(\Gamma)|=2h+s$.

\emph{The leading term.} First restrict to $m_{b,i},q_r\ge\eta c_K N^{2/3}$ for a fixed small $\eta>0$. On this set, \eqref{eq:agg-sing-asymptotic} and \eqref{eq:marked-asym} hold uniformly in $K$ and the endpoint assignment. Since all terms are nonnegative, the same relative error bounds hold after summing over endpoint assignments. By \eqref{eq:agg-critical-color-sum}, the edge, mark, and vertex factors combine with the normalization to give
\begin{equation}\label{eq:ft-constant-cancellation} \begin{aligned}
 &c_K^{3h/2} \left(\frac{\sqrt K}{\sqrt{2\pi}(K+1)^{3/2}}\right)^e \left(\frac1{\sqrt{2\pi K(K+1)}}\right)^s \left(\frac{(K+1)^2}{2}\right)^{|V(\Gamma)|}\\
 &\hspace{35mm}=\frac1{(4\pi)^s(16\pi^{3/2})^h}.
\end{aligned} \end{equation}
Here $e=3h+s$ gives $N^{-h}(c_K N^{2/3})^{(e-s)/2}=c_K^{3h/2}$, and we used $|V(\Gamma)|=2h+s$ and \eqref{eq:normalization}. On this region, inserting the unit shifts in \eqref{eq:ft-riemann} multiplies the product by $1+O_\Gamma((\eta c_K N^{2/3})^{-1})$. Lemma~\ref{lem:ft-side-limit} now gives the stated limit with all rescaled lengths at least $\eta$.

\emph{Removing the restriction.} Equations \eqref{eq:agg-global-bound}, \eqref{eq:ft-discrete-boundary}, and \eqref{eq:ft-scale-identity} bound the omitted contribution by $C_{\Gamma,U}(\eta+(c_K N^{2/3})^{-1})^{1/4}$. The integral has the same boundary bound. Let $N\to\infty$ and then $\eta\downarrow0$. This proves \eqref{eq:ft-fixed-limit}, uniformly on $U$.
\end{proof}

\subsection{A bound summable over diagrams}\label{sec:ft-tail}
We sum the diagram bounds for $h\le6p$ and count Wick pairings directly for $h>6p$.

\begin{lemma}[Counting diagrams]\label{lem:ft-count}
For $e,h\ge1$, the number of diagrams in $\mathcal D_{s,h}$ with $e$ edges is at most
\begin{equation}\label{eq:ft-count} C_s^e e^{h+s}. \end{equation}
The count is zero unless $h+1\le e\le3h+s$.
\end{lemma}

\begin{proof}
Apply \cite[Lemmas~4.2 and~4.3]{LZ25} in the real case. Choosing a corner for each face at its marked vertex increases the count by at most a factor of $(2e)^s$, which we absorb in \eqref{eq:ft-count}. The bounds on the number of edges follow from $e=h+|V(\Gamma)|$ and Lemma~\ref{lem:diagram-size}.
\end{proof}

\begin{theorem}[A uniform summable bound]\label{thm:ft-uniform-tail}
Let $K=o(N)$ and fix a compact set $U\subset(0,\infty)^s$. For $\boldsymbol n/(c_K N^{2/3})\in U$, let $A_{N,h}(\boldsymbol n)$ be the contribution of excess $h\ge1$ to \eqref{eq:connected-reduced},
\[ A_{N,h}(\boldsymbol n) =N^{-h}\lambda_K^{-p} \sum_{(\Gamma,\zeta)\in\mathcal{D}_{s,h}} F_{K,\Gamma,\zeta}(\boldsymbol n). \]
There is $C=C(s,U)$ such that
\begin{equation}\label{eq:ft-moderate-tail} A_{N,h}(\boldsymbol n) \le \left(C/\sqrt h\right)^h,\qquad1\le h\le6p. \end{equation}
Also
\begin{equation}\label{eq:ft-large-tail} \sup_{\boldsymbol n/(c_K N^{2/3})\in U}\sum_{h>6p} A_{N,h}(\boldsymbol n)\longrightarrow0. \end{equation}
In particular,
\begin{equation}\label{eq:ft-summable-tail} \lim_{H\to\infty}\limsup_{N\to\infty} \sup_{\boldsymbol n/(c_K N^{2/3})\in U} \sum_{h\ge H}A_{N,h}(\boldsymbol n)=0. \end{equation}
\end{theorem}

\begin{proof}
\emph{The range $1\le h\le6p$.} Fix a diagram and a set $J$ of regular edges. By \eqref{eq:ft-split-side} and Lemmas~\ref{lem:agg-uniform-colors} and~\ref{lem:ft-convolution}, the corresponding normalized contribution is at most
\[ C_s^e\left(\frac{K}{N}\right)^h \prod_{r=1}^s\binom{n_r+\beta_r-1}{n_r}, \]
where $\beta_r$ is the sum of $1/2$ for the mark and $1/4$ for each singular side of face $r$. Each edge has two sides, so $\sum_r \beta_r\le(s+e)/2\le3h/2+s$.

For $\beta>0$ and $n\ge1$, the product formula gives
\[ \binom{n+\beta-1}{n} =\frac{\beta}{n+\beta}\prod_{j=1}^n(1+\beta/j) \le\frac{\beta}{n}\,\mathrm e^\beta(1+n/\beta)^\beta. \]
For the inequality, bound $\sum_{j=1}^n\log(1+\beta/j)$ by the integral of the decreasing summand over $(0,n)$ and use $n\log(1+\beta/n)\le\beta$. The weighted AM--GM inequality gives
\[ \prod_r(1+n_r/\beta_r)^{\beta_r} \le\left(1+\frac p{\sum_r \beta_r}\right)^{\sum_r \beta_r} \le(1+p/h)^{3h/2+s}, \]
where the last inequality follows from the monotonicity of $x\log(1+p/x)$ and the bound $\sum_r \beta_r\le3h/2+s$. Using $\prod_r \beta_r\le\exp(\sum_r \beta_r)$ and $n_r\asymp_U p$, we obtain
\[ \prod_{r=1}^s\binom{n_r+\beta_r-1}{n_r} \le C_{s,U}^h p^{-s}(1+p/h)^{3h/2+s} \le C_{s,U}^h p^{3h/2}h^{-3h/2-s}, \]
where the last inequality uses $h\le6p$.

By \eqref{eq:ft-scale-identity} and $p\asymp_U c_K N^{2/3}$, the normalization contributes at most $C_U^hp^{-3h/2}$. Summing over the $2^e$ choices of $J$ gives a bound of $(C_{s,U}h^{-3/2})^h$ for each diagram. Summing \eqref{eq:ft-count} over $h+1\le e\le3h+s$ gives $\#\mathcal D_{s,h}\le(C_sh)^h$. Multiplying these two bounds proves \eqref{eq:ft-moderate-tail}.

\emph{The range $h>6p$.} For each $a\in[K]$, index the $2p$ occurrences of $X_a$ by $(t,+),(t,-)$, $1\le t\le p$, and denote their Wick pairing by $\eta_a$. The order in \eqref{eq:polygon-word} and the cyclic order in each trace determine two more pairings. In $\eta_0$ we pair $(t,-)$ with $(t',+)$, where $t'$ follows $t$ in cyclic order in the same trace. In $\eta_{K+1}$ we pair $(t,+)$ with $(t,-)$.

For two pairings $\eta,\pi$, define $d(\eta,\pi)$ to be $p$ minus the number of alternating cycles in their union, counting a common pair as a cycle of length two. The vertices of color $a$ correspond to the cycles of $\eta_a\cup\eta_{a+1}$. Since the graph has $Kp$ edges,
\begin{equation}\label{eq:ft-distance-identity} \sum_{a=0}^Kd(\eta_a,\eta_{a+1}) =(K+1)p-|V(\Upsilon)|=p+h. \end{equation}
Fix $\eta$. Construct $\pi$ by adding the pairs of $\eta$ in a fixed order. At stage $i+1$, pairing the two new points leaves the distance unchanged. Otherwise, we split one of the $i$ pairs already in $\pi$ and pair its endpoints with the new points in either order. This lengthens one alternating cycle without changing the number of cycles, so the distance increases by one (Figure~\ref{fig:matching-insertion}). Deleting the new points and rejoining their partners if necessary recovers the previous pairing. Thus each nontrivial insertion has $2i$ choices, independently of $\eta$.

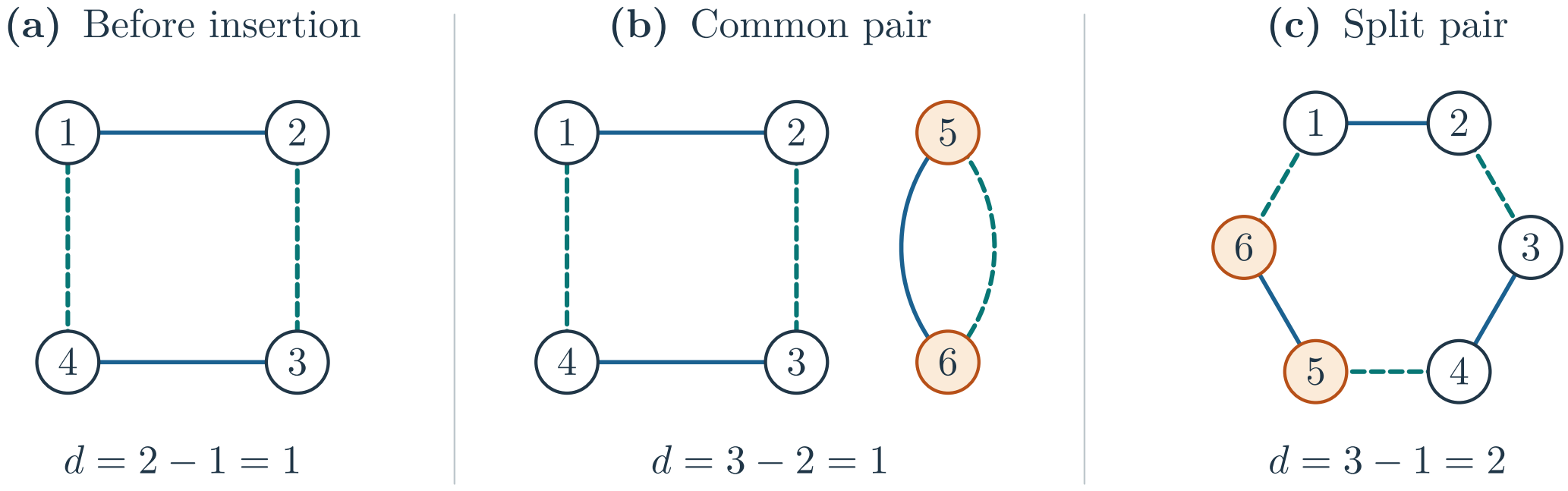
\begin{figure}[htbp]
\centering
\begin{tikzpicture}[gp,mpair/.style={draw=gpTeal,line width=1.15pt,dash pattern=on 3pt off 1.7pt}]
\draw[gp/sep] (2.37,-2.06)--(2.37,2.03) (7.86,-2.06)--(7.86,2.03);
\foreach \x/\lab/\titletext/\dist in {0/a/Before insertion/2-1=1,5.12/b/Common pair/3-2=1,10.5/c/Split pair/3-1=2}{
 \begin{scope}[xshift=\x cm]
 \node at (0,1.92) {\textbf{(\lab)}\enspace \titletext};
 \ifdim\x pt<8pt
   \ifdim\x pt>0pt
     \coordinate (5) at (1.55,1); \coordinate (6) at (1.55,-1);
     \draw[gp/step] (5) to[bend right=44] (6);
     \draw[mpair] (5) to[bend left=44] (6);
     \def\off{-0.77}
   \else \def\off{0}\fi
   \coordinate (1) at (\off-1,1); \coordinate (2) at (\off+1,1);
   \coordinate (3) at (\off+1,-1); \coordinate (4) at (\off-1,-1);
   \draw[mpair] (4)--(1);
 \else
   \foreach \i/\a in {1/120,2/60,3/0,4/-60,5/-120,6/-180} \coordinate (\i) at (\a:1.25);
   \draw[mpair] (4)--(5) (6)--(1);
   \draw[gp/step] (5)--(6);
 \fi
 \draw[gp/step] (1)--(2) (3)--(4);
 \draw[mpair] (2)--(3);
 \foreach \i in {1,...,4} \node[gp/v] at (\i) {$\i$};
 \ifdim\x pt>0pt \foreach \i in {5,6} \node[gp/v,draw=gpOrange,fill=gpSand] at (\i) {$\i$};\fi
 \node at (0,-1.86) {$d=\dist$};
 \end{scope}
}
\end{tikzpicture}
\caption{The solid edges belong to $\eta$ and the dashed edges to $\pi$. In (b) the common pair $\{5,6\}$ forms a second cycle. In (c) splitting $\{4,1\}$ in $\pi$ lengthens the original cycle from four to six points.}
\label{fig:matching-insertion}
\end{figure}

\FloatBarrier
Allow disconnected pairings and leave $\eta_{K+1}$ free. Over the $K+1$ transitions, a total distance of $m$ means exactly $m$ nontrivial insertions. Fixing their positions gives a count equal to the product of their weights. These weights are $2,4,\ldots,2(p-1)$ at each transition, with a total sum of $(K+1)p(p-1)$. Therefore
\begin{equation}\label{eq:ft-matching-count} \#\{\text{sequences of pairings with total distance }m\}\le\frac{((K+1)p^2)^m}{m!}. \end{equation}
Indeed, each set of $m$ distinct insertion positions contributes its product of weights in $m!$ orders to the $m$th power of the sum, even when some weights coincide. Taking $m=p+h$ in \eqref{eq:ft-distance-identity} gives
\[ A_{N,h}(\boldsymbol n) \le\lambda_K^{-p}N^{-h}\frac{((K+1)p^2)^{p+h}}{(p+h)!}. \]
For $h\ge6p$, the ratio of successive upper bounds is at most $(K+1)p/(7N)=O_U(p^{-1/2})$, by \eqref{eq:ft-scale-identity}. Since $p\asymp_U c_K N^{2/3}\to\infty$, the tail is at most twice the bound at $h=6p$ for large $N$. Applying the bounds $\lambda_K^{-1}\le(K+1)^{-1}$ and $(7p)!\ge(7p/\mathrm e)^{7p}$, we get
\[ \sum_{h>6p}A_{N,h}(\boldsymbol n) \le2\lambda_K^{-p}N^{-6p}\frac{((K+1)p^2)^{7p}}{(7p)!} \le(C_U/p^2)^p\longrightarrow0. \]
This proves \eqref{eq:ft-large-tail}. Combining it with the summable estimate \eqref{eq:ft-moderate-tail} gives \eqref{eq:ft-summable-tail}.
\end{proof}

\FloatBarrier
\section{Tree and cycle contributions and proofs of the main theorems}\label{sec:cycles-comparison}
In \eqref{eq:connected-reduced}, the contribution of trees is $N\lambda_K^{-p}\,\#\mathcal T_K(\boldsymbol n)$ and that of cycles is $\lambda_K^{-p}\,\#\mathcal C_K(\boldsymbol n)$. A tree has one face. Attaching trees to a cycle does not change its number of faces. Thus there are two faces if the cycle has an annular neighborhood and one if it has a M\"obius neighborhood.

\subsection{Tree and cycle limits}

\begin{proposition}[Tree and cycle limits]\label{prop:tree-cycle-limits}
Uniformly in $K\ge1$, as $n\to\infty$,
\begin{align}
 \lambda_K^{-n}\,\#\mathcal T_K(n) &=\frac{1}{\sqrt{\pi}}\left(\frac{c_K}{n}\right)^{3/2} (1+O(n^{-1})),\label{eq:tree-stirling-final}\\
 \lambda_K^{-n}\,\#\mathcal C_K(n) &=\frac14+O(n^{-1/2}).\label{eq:mobius-limit-final}
\end{align}
Uniformly in $K\ge1$, as $\min(n_1,n_2)\to\infty$,
\begin{equation}\label{eq:annular-asymptotic-final} \lambda_K^{-(n_1+n_2)}\,\#\mathcal C_K(n_1,n_2) =\frac{\sqrt{n_1n_2}}{\pi(n_1+n_2)} \bigl(1+O(n_1^{-1}+n_2^{-1})\bigr). \end{equation}
If $K=o(N)$ and $x_j=n_j/(c_K N^{2/3})$, then
\[ N\lambda_K^{-n}\,\#\mathcal T_K(n) =\frac1{\sqrt\pi\,x^{3/2}}+o(1),\qquad \lambda_K^{-n}\,\#\mathcal C_K(n)=\frac14+o(1), \qquad x=n/(c_K N^{2/3}), \]
and the two-face limit is $\sqrt{x_1x_2}/(\pi(x_1+x_2))$. These limits are uniform when the rescaled arguments lie in compact subsets of $(0,\infty)$.
\end{proposition}

\begin{proof}
\emph{Trees.} Root the tree at the corner of color $0$ that lies $K$ steps after the mark along the boundary walk. This gives a Fuss--Catalan tree. Conversely, the mark lies $K$ steps before the root. Thus $\#\mathcal T_K(n)=R_K(n,1)$ by Definition~\ref{def:raney-numbers}. Taking $d=1$ in \eqref{eq:raney-uniform-asym} gives \eqref{eq:tree-stirling-final}, since $\tau/\sqrt{2\pi K(K+1)}=c_K^{3/2}/\sqrt{\pi}$.

\smallskip\noindent\emph{Annular graphs.} For fixed $K,n_1,n_2$, consider the complex Gaussian analogue of $P_N P_N^{\top}$, with the same normalization of its factors. Arizmendi and Mingo~\cite[Remark~8.13, equation~(8.6)]{AM25} give its annular count. The real case allows both directions~\cite{Redelmeier14}, so doubling gives
\begin{equation}\label{eq:annular-exact-final} \#\mathcal C_K(n_1,n_2) =\frac{2n_1n_2}{\tau(n_1+n_2)} \binom{(K+1)n_1}{n_1}\binom{(K+1)n_2}{n_2}. \end{equation}
Applying the uniform Stirling estimate \eqref{eq:binomial-stirling-uniform} to both binomial coefficients proves \eqref{eq:annular-asymptotic-final}.

\smallskip\noindent\emph{M\"obius graphs.} Cut across one of the $\ell$ edges around the cycle (Figure~\ref{fig:cycle-root-factors}). On the resulting strip specify the first side and its boundary direction. Let $S_\ell(p,q)$ count such strips with $p,q$ corners of color $K$ on the two sides, respectively. We keep all the attached trees and omit the face marks. Each side has an upper turn and hence reaches color $K$, so $p,q\ge1$. Let $\mathcal C_{K,\ell}(\boldsymbol n)$ be the subset of $\mathcal C_K(\boldsymbol n)$ with core length $\ell$.

\begin{figure}[htbp]
\centering
\begin{tikzpicture}[gp]
\draw[gp/sep] (0,-1.81)--(0,1.93);
\foreach \x/\ab/\name/\topid/\botid in {-3.72/a/Annulus/A/B,3.72/b/M\"obius band/B/A}{
 \begin{scope}[xshift=\x cm]
  \node at (0,1.73) {\textbf{(\ab)}\enspace \name};
  \path[fill=gpPale] (-2.57,-.85) rectangle (2.57,.85);
  \draw[gp/thin,densely dashed] (-2.57,-.85)--(-2.57,.85) (2.57,-.85)--(2.57,.85);
  \draw[gp/thin,dash pattern=on 4pt off 2pt] (-2.57,0)--(2.57,0);
  \node[gp/note,fill=gpPale] at (0,0) {core of length $\ell$};
  \draw[gp/step,gp/mid] (-2.57,.85)--(2.57,.85);
  \ifdim\x pt<0pt
   \draw[gpTeal,line width=1.05pt,gp/mid] (2.57,-.85)--(-2.57,-.85);
   \node at (0,-1.54) {$\ell$ cuts on face $1$};
  \else
   \draw[gp/step,gp/mid] (-2.57,-.85)--(2.57,-.85);
   \node at (0,-1.54) {$2\ell$ cuts on the single face};
  \fi
  \foreach \u/\v/\id/\anc in {-2.57/.85/A/east,-2.57/-.85/B/east,2.57/.85/\topid/west,2.57/-.85/\botid/west}{
    \node[gp/dot] at (\u,\v) {};
    \node[anchor=\anc,inner sep=4pt] at (\u,\v) {$\id$};
  }
 \end{scope}
}
\end{tikzpicture}
\caption{Identify endpoints with the same letter. In (a) the top boundary goes around the core once, and the bottom boundary has two possible directions. In (b) the top side continues along the bottom side, so one boundary goes around the core twice.}
\label{fig:cycle-root-factors}
\end{figure}
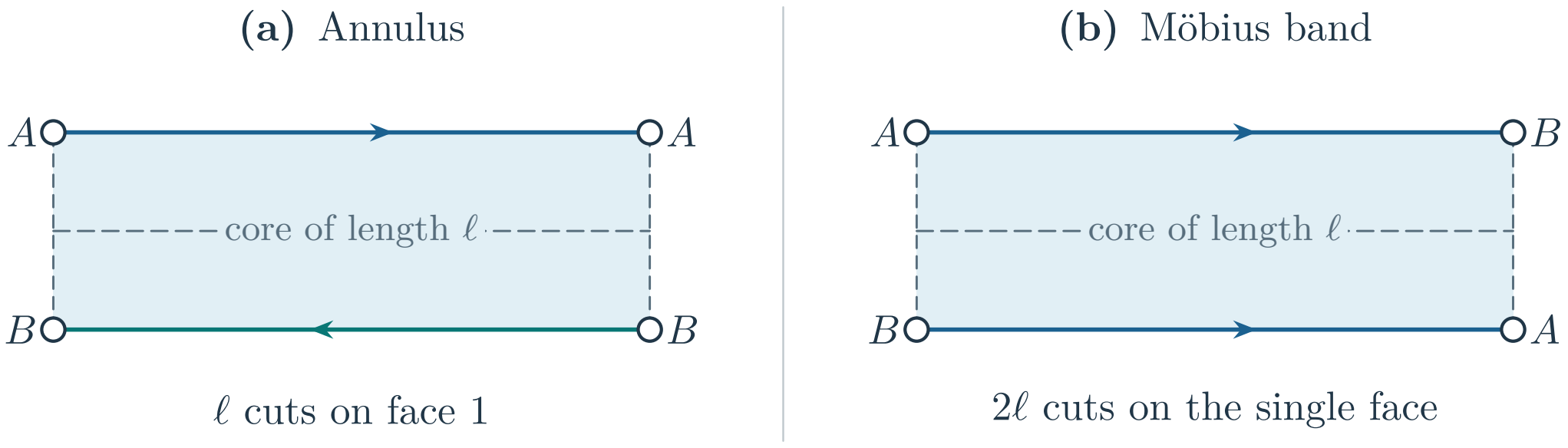

In the annular case there are $\ell$ cuts along the directed boundary of face $1$. Conversely, close the strip without a twist. There are $pq$ ways to mark the two faces and two choices of direction on face $2$. Hence
\[ \ell\,\#\mathcal C_{K,\ell}(p,q)=2pq\,S_\ell(p,q). \]
For M\"obius closure, the single boundary follows the core twice, giving $2\ell$ cuts and $n$ choices of mark. Thus
\[ 2\ell\,\#\mathcal C_{K,\ell}(n)=n\sum_{p+q=n}S_\ell(p,q). \]
These identities count objects with a specified cut, including when the unmarked cycle is periodic. Eliminating $S_\ell$ and summing over $\ell$ gives
\begin{equation}\label{eq:mobius-annulus-count} \#\mathcal C_K(n) =\frac n4\sum_{j=1}^{n-1} \frac{\#\mathcal C_K(j,n-j)}{j(n-j)}. \end{equation}
Substituting \eqref{eq:annular-exact-final} gives
\begin{equation}\label{eq:mobius-count-final} \#\mathcal C_K(n) =\frac{1}{2\tau}\sum_{j=1}^{n-1} \binom{(K+1)j}{j}\binom{(K+1)(n-j)}{n-j}. \end{equation}
This is zero for $n=1$. By \eqref{eq:binomial-stirling-uniform},
\[ \lambda_K^{-n}\,\#\mathcal C_K(n) =\frac1{4\pi}\sum_{j=1}^{n-1} \frac{1+O(j^{-1}+(n-j)^{-1})}{\sqrt{j(n-j)}}. \]
Splitting at $n/2$ gives $\sum_{j=1}^{n-1}j^{-3/2}(n-j)^{-1/2}=O(n^{-1/2})$. The integrand $[x(1-x)]^{-1/2}$ is monotone on each half of $(0,1)$, and its integral over either end interval of width $1/n$ is $O(n^{-1/2})$. Hence the sum of $1/\sqrt{j(n-j)}$ differs from $\int_0^1[x(1-x)]^{-1/2}\,\dd x=\pi$ by $O(n^{-1/2})$. This proves \eqref{eq:mobius-limit-final}.

For $K=o(N)$, \eqref{eq:normalization} gives $c_K N^{2/3}\to\infty$. The three rescaled limits follow by substitution, uniformly on compact subsets.
\end{proof}

\FloatBarrier

\subsection{Proofs of the main theorems}

\begin{proof}[Proof of Theorem~\ref{thm:main}]
Fix $s\ge1$ and $0<\tau_1<\tau_2<\infty$. In \eqref{eq:main-comparison}, rounding down changes each rescaled Wishart power by less than $N^{-2/3}$. For large $N$ both rescaled vectors lie in $[\tau_1/2,\tau_2]^s$. As $K=o(N)$, the powers tend uniformly to infinity.

First restrict each cumulant to excess $h<H$, where $H$ is fixed. By Lemma~\ref{lem:diagram-size}, each diagram has at most $3H+s$ edges, so the list of possible diagrams is finite and independent of $K$ and $N$. Theorem~\ref{thm:ft-fixed-limit} and Lemma~\ref{lem:ft-side-limit} give the same continuous limit in both models for each diagram, uniformly on $[\tau_1/2,\tau_2]^s$. The same holds for trees and cycles by Proposition~\ref{prop:tree-cycle-limits}. Neither occurs for $s\ge3$. Since the limiting functions are uniformly continuous, the rounding error tends uniformly to zero. Thus the two sums over $h<H$ differ by $o(1)$ uniformly.

In both models, \eqref{eq:ft-summable-tail} shows that the sum over $h\ge H$ tends uniformly to zero as $N\to\infty$ and then $H\to\infty$. Hence the full cumulants differ by $o(1)$ uniformly. The same argument bounds each cumulant uniformly and applies to every subset of the $s$ trace powers.

Apply \eqref{eq:moment-cumulant} and replace the cumulants in each product one at a time. Since the other factors are uniformly bounded, each replacement changes the product by $o(1)$ uniformly. Summing over the finitely many partitions proves \eqref{eq:main-comparison}. The same bounds on the cumulants show that both mixed trace moments are uniformly bounded.
\end{proof}

\begin{proof}[Proof of Theorem~\ref{thm:leading-singular-values}]
We compare the Laplace transforms of the factorial moment measures at the edge. Write $y_i=c_K(2N)^{2/3}\log(s_i^2/\lambda_K)$ and $Z_N(t)=\sum_i e^{ty_i}$, taking $K=1$ for Wishart. Then $Z_N(m/[c_K(2N)^{2/3}])=\lambda_K^{-m}\Tr (P_N P_N^{\top})^m$. For $t>0$, take $m=\lfloor t c_K(2N)^{2/3}\rfloor$. Since $c_K N^{2/3}\to\infty$, the argument of $Z_N$ tends to $t$, as does $\lfloor m/c_K\rfloor/(2N)^{2/3}$ for Wishart. Replacing either exponent by $t$ changes each mixed moment by $o(1)$. Indeed, for $u$ near $t>0$ we have $|y|e^{uy}\le C_t(e^{ty/2}+e^{2ty})$, and each real power is bounded by the sum of the adjacent integer powers. Thus Theorem~\ref{thm:main} compares the expectations of products of $Z_N(t_j)$ for all fixed $t_j>0$. In the expansion of such a product, the exponents add whenever indices coincide. Inclusion--exclusion restricts the sum to distinct indices and gives the desired comparison of Laplace transforms.

If $t,R>0$, then
\[ \sum_{y_i<-R}e^{ty_i}\le e^{-tR/2}Z_N(t/2),\qquad \sum_{y_i>R}e^{ty_i}\le e^{-tR}Z_N(2t). \]
For a transform of order $\ell$, apply these estimates to coordinate $j$, multiply by $\prod_{b\ne j}Z_N(t_b)$, and sum over $j$. By Theorem~\ref{thm:main}, the contribution from outside $[-R,R]^\ell$ is $O_{\boldsymbol t}(e^{-R\min_j t_j/2})$ uniformly in $N$.

On bounded intervals the logarithmic and affine Wishart coordinates differ by $o(1)$. Thus Soshnikov's Wishart limit~\cite[Theorem~1]{Sos02} also holds in logarithmic coordinates on these intervals. Since $\#\{i:|y_i|\le R\}\le e^R Z_N(1)$, the higher moment bounds give uniform integrability of products of point counts. Hence the Wishart factorial moment measures converge on bounded intervals. By the tail estimate, we may let $R\to\infty$. The full Wishart transforms therefore converge to those of the GOE Airy point process, and the comparison above gives the same limit for the product. Soshnikov's criterion~\cite[Lemma~2]{Sos02} now implies that $(y_1,\ldots,y_k)$ converges in distribution to the $k$ largest points of the GOE Airy point process in decreasing order. For fixed $j$, we have $y_j=O_{\mathbb P}(1)$. Taylor's formula therefore gives
\[ c_K(2N)^{2/3}\left(\lambda_K^{-1}s_j^2-1\right)=y_j+o_{\mathbb P}(1). \]
This proves Theorem~\ref{thm:leading-singular-values}.
\end{proof}

 \section{Extensions}\label{sec:extensions}

A general product model associated with a word is defined as follows.

\begin{quote}
\noindent\textbf{Ginibre Word Product Model}
For an integer \(K=K_N\ge1\), let \(X_1,\ldots,X_K\) be independent
\(N\times N\) real Ginibre matrices, each with independent centered Gaussian
entries of variance \(1/N\). Let \(w=w_1\cdots w_K\in[K]^K\) be a
deterministic word, and define
\begin{equation} \label{wordproduct}
  P_w=X_{w_1}\cdots X_{w_K}.
\end{equation}
\end{quote}
Important special cases include:
\begin{itemize}
  \item the single-power model: \(w=1^K\);
  \item the independent-product model: \(w=12\cdots K\);
  \item the repeatedly independent product model:
        \(w=1^{i_1}2^{i_2}\cdots q^{i_q}\), with
        \(\sum_{j=1}^q i_j=K\);
  \item the repeatedly independent block-product model:
        \(w=1\,2\,\cdots\,\lceil K/2\rceil\,\cdots\,2\,1\),
        with the central letter repeated when \(K\) is even.
\end{itemize}
The single-power model and the independent-product model are the two extreme
word-product models: in terms of admissible Wick pairings in the mixed
moments, all other word-product models interpolate between them.

Introduce
\begin{align}
  T_{N,w}({\bf{n}})=\prod_{j=1}^s \Tr \Big(\frac{P_w P_{w}^\top }{\lambda_K}\Big)^{n_j},
  \quad
  \lambda_K=\frac{(K+1)^{K+1}}{K^K}.
\end{align}
Our primary goal in this
 secttion is to establish  some  comparison theorem  between different word-product models.

\subsection{Single GinOE power}\label{sec:power-ind-comparison}

 We first compare the two product models $X_1^K$ and  $P_N=X_1\cdots X_K$.

\begin{theorem}[Single power comparison
]\label{prop:power-comparison}  Consider the independent-product model \(w=12\cdots K\) and the single-power model \(w'=1^K\).  For every   fixed integer $s\ge1$ and  every  fixed constants $0<\tau_1<\tau_2<\infty$, if  $K=(\log N)^{o(1)}$
 as $N\to \infty$, then
\begin{equation}\label{eq:word-comparison-power}
 0\le  \E\!\left[T_{N,w'}({\bf{n}})\right] - \E\!\left[T_{N,w}({\bf{n}})\right]  =o(1),
\end{equation}
uniformly over all integers $n_r\in[c_K N^{2/3}\tau_1,c_K N^{2/3}\tau_2]$,
where \(c_K\) is defined in \eqref{eq:normalization}.
\end{theorem}

\begin{proof}[Sketched proof]
Keep the positions $(t,a,\epsilon)$ in \eqref{eq:polygon-word}. For $X_1^K$ we may pair positions with different values of $a$. Each pairing still has weight $\lambda_K^{-p}N^{-h}$, where $h=Kp-|V(\Upsilon)|$ and $p=\sum_{j=1}^s n_j$. By Proposition~\ref{prop:wick} and its proof, the difference of the normalized cumulants is the sum of these weights over the additional connected pairings.

\emph{Comparison for a fixed diagram.} In the index expansion \eqref{eq:trace-indices}, call the second subscript of $i_{t,a}^\epsilon$ its height. The heights along each face run through $0,1,\ldots,K,K-1,\ldots,0$ in each period. A side at position $a$ has row end at height $a-1$ and column end at height $a$. Different visits to a vertex may now have different heights. At a leaf, the two successive steps retrace each other. Pruning the leaf thus removes a pair with equal values of $a$ and leaves the height unchanged. In particular, the tree contributions agree.

Fix a diagram $(\Gamma,\zeta)$ with $e$ edges and excess $h$. Here we include cycles by retaining just the vertices carrying marks after pruning, so $e\le s$ when $h=0$. Read both sides of a chain from the same end, irrespective of the face directions. Since rows are glued to rows and columns to columns, the corresponding steps have equal increments. The two height paths are therefore
\[ x_0,\ldots,x_L \qquad\text{and}\qquad x_0+d,\ldots,x_L+d. \]
For $d=0$ we recover the edge kernel in \eqref{eq:edge-path-sum}. If $d\ne0$, each path misses at least one of $0,K$. This gives the extra decay needed below.

Fix the first and last steps on both sides of each chain. The steps on the two sides are paired in order, even when both sides belong to the same face. Thus the paths and corner trees recover the pairing as in Proposition~\ref{prop:reconstruction}. Each corner factor in \eqref{eq:corner-full} depends only on the two steps at that corner. We use $z_r\partial_{z_r}C_\sigma$ at the mark on face $r$ and assign each unmarked diagram corner to the side following it as in Section~\ref{sec:sec5}. For side lengths $u,v$ the chain coefficient, multiplied by $\lambda_K^{-(u+v)}$, is bounded by
\begin{equation}\label{eq:power-chain}
\begin{cases}
CK(u+v+1)^{-3/2},&d=0,\\
(CK)^C(u+1)^{-3/2}(v+1)^{-3/2},&d\ne0,
\end{cases}
\end{equation} for some constant $C>0$.
The first bound follows from Lemma~\ref{lem:aggregated-edge-estimates}. To see the second, consider the walk on directed unit steps in $[0,K]$ with transition probabilities
\[ P_{\alpha\beta}=C_\sigma(\lambda_K^{-1})^2 h_\beta/h_\alpha,\qquad \alpha=(i,j),\quad\beta=(j,k), \]
where $\sigma$ is the passage $i,j,k$ and $h_{(i,i\pm1)}=h_{i\pm}$ in \eqref{eq:agg-h-explicit}. All other entries are zero. The row sums are one by \eqref{eq:corner-full}. Starting with $i\to i+1$ or $i\to i-1$, the probability of continuing straight to $K$ or $0$ is respectively $\tau^{K-i-1}/(K-i)$ or $\tau^{i-1}/i$. Both are at least $1/K$. Since the walk turns at the endpoints, it reaches either prescribed endpoint within $2K$ steps with probability at least $K^{-2}$.

Thus the probability of missing that endpoint for $L$ steps is at most $C\exp(-cL/K^3)$. Since $\max h_\alpha/\min h_\alpha\le CK^2$, telescoping gives the bound $CK^2\exp(-cL/K^3)$ for the sum of the squared weights of such paths at $\lambda_K^{-1}$ with a fixed first step. Either path determines the other. Cauchy--Schwarz inequality therefore gives the same bound for the sum of the products of their weights. For each corner, Lemma~\ref{lem:uniform-raney} bounds the probability mass $\lambda_K^{-m}[z^m]C_\sigma(z)/C_\sigma(\lambda_K^{-1})$ by $C(m+1)^{-3/2}$. In a convolution of at most $L$ such factors at $m>0$, one index is at least $m/L$. Thus the convolution is bounded by $CL^{5/2}(m+1)^{-3/2}$, also for $m=0$. Applying this on both sides and summing over $L$ proves \eqref{eq:power-chain}.

Let $J$ be the set of chains with $d\ne0$. In every additional pairing $|J|\ge1$. By \eqref{eq:power-chain} these chains have the same decay as the regular edges in Section~\ref{sec:sec5}. Hence \eqref{eq:marked-bound}, \eqref{eq:ft-split-side} and Lemma~\ref{lem:ft-convolution} bound the additional contribution for fixed $J$ by
\[ (CK)^{C(e+s)}N^{-h}\prod_{r=1}^s\binom{n_r+\beta_r-1}{n_r},\qquad
\sum_r\beta_r=\frac{s+e-|J|}{2}\le\frac{3h}{2}+s-\frac12, \]
where $\beta_r$ is $1/2$ plus $1/4$ for each side on face $r$ outside $J$. The bound includes at most $(2K)^{4e}$ choices of endpoint steps. For a fixed diagram, $n_r\asymp p$ and $p^{3/2}/N=O(1/K)$ give
\[ N^{-h}\prod_{r=1}^s\binom{n_r+\beta_r-1}{n_r}
=O_{\Gamma,s}\!\left(N^{-h}p^{(e-|J|-s)/2}\right)=O_{\Gamma,s}(p^{-1/2}). \]
Thus for fixed $K$ the additional contribution is $O_{\Gamma,s,K}(p^{-1/2})$. For $K$ as in the proposition it is still $o(1)$. This proves that the limit in \eqref{eq:ft-fixed-limit} is unchanged and also covers cycles.

\emph{Summation over diagrams.} For $1\le h\le Kp$, the binomial estimate in the proof of Theorem~\ref{thm:ft-uniform-tail} bounds the product of binomial coefficients by $C^h p^{-s}(1+p/h)^{3h/2+s-1/2}$. Using $1+p/h\le(K+1)p/h$, $e\le3h+s$ and Lemma~\ref{lem:ft-count}, we bound the sum over all diagrams and nonempty $J$, including cycles, by
\[ \frac{(CK)^C}{\sqrt p}\left(1+\sum_{h\ge1}\Big(\frac{(CK)^C}{\sqrt h}\Big)^h\right)
\le \frac{\exp\{(CK)^C\}}{\sqrt p}=o(1). \]
Here $C$ depends only on $s,\tau_1,\tau_2$, and we used $\sum_{h\ge0}A^h/\sqrt{h!}\le\sqrt2\exp(A^2)$ and $K=(\log N)^{o(1)}$. The same argument applies to every subset of the traces. The normalized cumulants for $P_N$ are uniformly bounded by the proof of Theorem~\ref{thm:main}, so \eqref{eq:moment-cumulant} gives the result.
\end{proof}

\subsection{Mixed products associated with a single word}\label{sec:single-word}
\begin{theorem}[Products associated with a single word]\label{thm:single-word}

If    \(K\) is fixed, or
\(K=(\log N)^{o(1)}\) as \(N\to\infty\)
 then
\[
  \mathbb E[T_{N,w}(\boldsymbol n)]=(1+o(1)) \,\mathbb E[T_{N,12\cdots K}(\boldsymbol n)].
\]
Further, for  $s_1\ge\cdots\ge s_N$ as  the singular values of $P_w$,
\[ \left(\frac{2(K+1)}{K}\right)^{1/3}\left(\frac NK\right)^{2/3}
\left(\frac{s_1^2}{\lambda_K}-1,\ldots,\frac{s_k^2}{\lambda_K}-1\right) \]
converges in distribution to the $k$ largest points of the GOE Airy point process in decreasing order.
\end{theorem}

\begin{proof}
In the covariance expansion \eqref{eq:real-cov}, the factor \(\delta_{ab}\) for
the independent-product model is replaced by \(\delta_{w_a w_b}\) for the word
model \(P_w\), and by \(1\) for the single-power model \(X_1^K\). All other
factors are unchanged and nonnegative. Since
\[
  0\le \delta_{ab}\le \delta_{w_a w_b}\le1,
\]
we obtain, for every \(N\), every word \(w\), and every positive integer tuple
\(\boldsymbol n\),
\[
  \mathbb E[T_{N,12\cdots K}(\boldsymbol n)]
  \le
  \mathbb E[T_{N,w}(\boldsymbol n)]
  \le
  \mathbb E[T_{N,1^K}(\boldsymbol n)].
  \tag{1}
\]
The single-power comparison, Theorem~\ref{prop:power-comparison}, shows that
the two extreme terms differ by \(o(1)\), uniformly in the stated edge range.
Hence (1) gives the asserted mixed trace-moment comparison for \(P_w\),
uniformly over \(w\).

 It remains to transfer this comparison to the singular values, which is done
in essentially the same way as in the independent-product model.
\end{proof}

\subsection{Products of complex and quaternionic Ginibre matrices}
For the word-product model in \eqref{wordproduct}, in both the complex and
quaternionic cases, our main theorems  remain valid.

\subsection{Products of i.i.d. random matrices with symmetric subgaussian entries}

For fixed \(K\), the mixed moments of the i.i.d. model are bounded above by
those of a larger Wishart matrix \cite{Sos02}, an argument arising from
extensive discussions between Yandong Gu and Liu. Combining this bound with the
Tracy--Widom law already established for the word-product model yields the same
conclusion in the i.i.d. case. The same approach should work when \(K\) grows
slowly, as in the present paper.

\section*{AI disclosure}
The authors proposed working with monomials and comparing the asymptotics of the diagram functions, following Okounkov \cite{Okounkov} and our earlier works
\cite{LZ25,LZ26}, partly with the aim of using high moments to give a new proof of the Tracy--Widom law for products of complex Gaussian matrices established in \cite{LWW23}.  This removed the need for exact identities that cancel the tree contributions, as in~\cite{LZ25,LZ26}. ChatGPT-5.6 then completed an earlier proof of the edge limit for products of complex Gaussian matrices using the language of constellations on orientable surfaces~\cite{Chapuy09}. That proof relied on the complex Gaussian structure.
At that stage, ChatGPT-5.6 was unable to extend the proof to real  Gaussian case.

The authors isolated the transfer-matrix method from the complex proof and rewrote the argument using polygon gluings and diagram functions from the moment method used in~\cite{LZ25,LZ26}. This led to the proof for products of real Gaussian matrices. The authors also proposed using Raney numbers to count the attached trees and estimate the coefficients of the edge kernel.
The authors take full responsibility for the proofs and all mathematical content of this paper.

The authors also used AI to generate the Lean verification of this paper. The website is available at \url{https://the8ravo.github.io/ginibre-products-lean/}.

\section*{Acknowledgments}
We thank Xiuning Chen, Ruohan Geng, Yandong Gu, Hui Xiao, and Yuanyuan Xu for
valuable discussions. We especially cherish the memory of Y. Gu. This work was
supported by the National Natural Science Foundation of China under Grant
No.~ \#12371157.


\begin{thebibliography}{99}
\setlength{\itemsep}{2pt plus 1pt minus .5pt}

\bibitem{Adell22} J. A. Adell, Probabilistic Stirling numbers of the second kind and applications, \emph{J. Theoret. Probab.} \textbf{35} (2022), 636--652. \href{https://doi.org/10.1007/s10959-020-01050-9}{doi:10.1007/s10959-020-01050-9}.

\bibitem{Ahn22} A. Ahn, Fluctuations of $\beta$-Jacobi product processes, \emph{Probab. Theory Related Fields} \textbf{183} (2022), 57--123. \href{https://doi.org/10.1007/s00440-022-01109-0}{doi:10.1007/s00440-022-01109-0}.

\bibitem{AP23}
A. Ahn and R. Van Peski, Lyapunov exponents for truncated unitary and Ginibre matrices, \emph{Ann. Inst. Henri Poincar\'e Probab. Stat.} \textbf{59} (2023), no.~2, 1029--1039.

\bibitem{ABK14}
G. Akemann, Z. Burda and M. Kieburg, Universal distribution of Lyapunov exponents for products of Ginibre matrices, \emph{J. Phys. A} \textbf{47} (2014), no.~39, 395202, 35 pp.

\bibitem{ABK19} G. Akemann, Z. Burda and M. Kieburg, From integrable to chaotic systems: universal local statistics of Lyapunov exponents, \emph{EPL} \textbf{126} (2019), 40001. \href{https://doi.org/10.1209/0295-5075/126/40001}{doi:10.1209/0295-5075/126/40001}.

\bibitem{ABK20} G. Akemann, Z. Burda and M. Kieburg, Universality of local spectral statistics of products of random matrices, \emph{Phys. Rev. E} \textbf{102} (2020), 052134. \href{https://doi.org/10.1103/PhysRevE.102.052134}{doi:10.1103/PhysRevE.102.052134}.

\bibitem{AIK13} G. Akemann, J. R. Ipsen and M. Kieburg, Products of rectangular random matrices: Singular values and progressive scattering, \emph{Phys. Rev. E} \textbf{88} (2013), 052118. \href{https://doi.org/10.1103/PhysRevE.88.052118}{doi:10.1103/PhysRevE.88.052118}.

\bibitem{AKW13} G. Akemann, M. Kieburg and L. Wei, Singular value correlation functions for products of Wishart random matrices, \emph{J. Phys. A: Math. Theor.} \textbf{46} (2013), no. 27, 275205. \href{https://doi.org/10.1088/1751-8113/46/27/275205}{doi:10.1088/1751-8113/46/27/275205}.

\bibitem{Alexeev10}
N. Alexeev, F. G\"otze and A. Tikhomirov, Asymptotic distribution of singular values of powers of random matrices, \emph{Lith. Math. J.} \textbf{50} (2010), no.~2, 121--132.

\bibitem{AM25} O. Arizmendi and J. A. Mingo, Second order cumulants: Second order even elements and $R$-diagonal elements, \emph{Ann. Inst. Henri Poincar\'e Comb. Phys. Interact.} \textbf{12} (2025), no. 2, 265--318. \href{https://doi.org/10.4171/AIHPD/176}{doi:10.4171/AIHPD/176}.

\bibitem{Bellman54}
R. Bellman, Limit theorems for non-commutative operations. I, \emph{Duke Math. J.} \textbf{21} (1954), 491--500. \href{https://doi.org/10.1215/S0012-7094-54-02149-1}{doi:10.1215/S0012-7094-54-02149-1}.

\bibitem{BQ16-2}
Y. Benoist and J.-F. Quint, \emph{Random Walks on Reductive Groups}, Springer, Cham, 2016.

\bibitem{BQ16} Y. Benoist and J.-F. Quint, Central limit theorem for linear groups, \emph{Ann. Probab.} \textbf{44} (2016), 1308--1340. \href{https://doi.org/10.1214/15-AOP1002}{doi:10.1214/15-AOP1002}.

\bibitem{Bessis}
D. Bessis, C. Itzykson, and J.~B. Zuber, Quantum field theory techniques in
graphical enumeration, \emph{Adv. in Appl. Math.} \textbf{1} (1980), no. 2,
109--157. MR0603127.

\bibitem{BL85} P. Bougerol and J. Lacroix, \emph{Products of Random Matrices with Applications to Schr\"odinger Operators}, Progress in Probability and Statistics, vol.~8, Birkh\"auser, Boston, 1985. \href{https://doi.org/10.1007/978-1-4684-9172-2}{doi:10.1007/\allowbreak 978-1-4684-9172-2}.

\bibitem{Bryc}
W. Bryc and V. Pierce, Duality of real and quaternionic random matrices,
Electron. J. Probab. 14 (2009), 452--476.
doi:10.1214/EJP.v14-606.

\bibitem{Bucaj19} V. Bucaj, D. Damanik, J. Fillman, V. Gerbuz, T. VandenBoom, F. Wang and Z. Zhang, Localization for the one-dimensional Anderson model via positivity and large deviations for the Lyapunov exponent, \emph{Trans. Amer. Math. Soc.} \textbf{372} (2019), no. 5, 3619--3667. \href{https://doi.org/10.1090/tran/7832}{doi:10.1090/tran/7832}.

\bibitem{buryak2017matrix}
A. Buryak and R. J. Tessler, Matrix models and a proof of the open analog of
Witten's conjecture, \emph{Comm. Math. Phys.} \textbf{353} (2017), no. 3,
1299--1328.
\href{https://doi.org/10.1007/s00220-017-2899-5}{doi:10.1007/s00220-017-2899-5}.

\bibitem{Chapuy09} G. Chapuy, Asymptotic enumeration of constellations and related families of maps on orientable surfaces, \emph{Combin. Probab. Comput.} \textbf{18} (2009), no. 4, 477--516. \href{https://doi.org/10.1017/S0963548309009808}{doi:10.1017/\allowbreak S0963548309009808}.

\bibitem{CN84} J. E. Cohen and C. M. Newman, The stability of large random matrices and their products, \emph{Ann. Probab.} \textbf{12} (1984), 283--310. \href{https://doi.org/10.1214/aop/1176993291}{doi:10.1214/\allowbreak aop/1176993291}.

\bibitem{CPV93}
A. Crisanti, G. Paladin and A. Vulpiani, \emph{Products of Random Matrices in Statistical Physics}, Springer Series in Solid-State Sciences, vol.~104, Springer, Berlin, 1993.

\bibitem{DHSSY26} B. Dadoun, S. Hayou, H. Salam, M. E. A. Seddik and P. Youssef, On the stability of the Jacobian matrix in deep neural networks, preprint (2025), revised 2026, \href{https://arxiv.org/abs/2506.08764v3}{arXiv:2506.08764v3}.

\bibitem{DR26} S. Dartois and A. A. Rahman, Combinatorics and loop equations for antisymmetrised and Hermitised matrix product ensembles, preprint (2026), \href{https://arxiv.org/abs/2609.36332}{arXiv:2609.36332}.

\bibitem{Deift17}
P. Deift, Some open problems in random matrix theory and the theory of integrable systems. II, \emph{SIGMA Symmetry Integrability Geom. Methods Appl.} \textbf{13} (2017), Paper No.~016, 23 pp.

\bibitem{Dong26} Q. Dong, The largest Lyapunov exponent for products of rotationally invariant random matrices, \emph{Statist. Probab. Lett.} \textbf{234} (2026), 110703. \href{https://doi.org/10.1016/j.spl.2026.110703}{doi:10.1016/j.spl.2026.110703}.

\bibitem{Drogin25}
R. Drogin, Localization of one-dimensional random band matrices, Preprint, \href{https://arxiv.org/abs/2508.05802}{arXiv:2508.05802} (2025).

\bibitem{DP21} G. Dubach and Y. Peled, On words of non-Hermitian random matrices, \emph{Ann. Probab.} \textbf{49} (2021), 1886--1916. \href{https://doi.org/10.1214/20-AOP1496}{doi:10.1214/20-AOP1496}.

\bibitem{Ducatez19} R. Ducatez, A forward--backward random process for the spectrum of 1D Anderson operators, \emph{Electron. Commun. Probab.} \textbf{24} (2019), no. 69, 1--13. \href{https://doi.org/10.1214/19-ECP232}{doi:10.1214/19-ECP232}.

\bibitem{FS10} O. N. Feldheim and S. Sodin, A universality result for the smallest eigenvalues of certain sample covariance matrices, \emph{Geom. Funct. Anal.} \textbf{20} (2010), 88--123. \href{https://doi.org/10.1007/s00039-010-0055-x}{doi:10.1007/s00039-010-0055-x}.

\bibitem{Forrester13}
P. J. Forrester, Lyapunov exponents for products of complex Gaussian random matrices, \emph{J. Stat. Phys.} \textbf{151} (2013), no.~5, 796--808. \href{https://doi.org/10.1007/s10955-013-0732-9}{doi:10.1007/s10955-013-0732-9}.

\bibitem{FL15} P. J. Forrester and D.-Z. Liu, Raney distributions and random matrix theory, \emph{J. Stat. Phys.} \textbf{158} (2015), 1051--1082. \href{https://doi.org/10.1007/s10955-014-1150-4}{doi:10.1007/s10955-014-1150-4}.

\bibitem{FL16}
P. J. Forrester and D.-Z. Liu, Singular values for products of complex Ginibre matrices with a source: hard edge limit and phase transition, \emph{Commun. Math. Phys.} \textbf{344} (2016), no.~1, 333--368.

\bibitem{FK60} H. Furstenberg and H. Kesten, Products of random matrices, \emph{Ann. Math. Statist.} \textbf{31} (1960), no. 2, 457--469. \href{https://doi.org/10.1214/aoms/1177705909}{doi:10.1214/aoms/1177705909}.

\bibitem{GKGLT26} F. Gerbino, D. Kim, G. Giachetti, A. De Luca and X. Turkeshi, Universal purification dynamics in real non-unitary quantum processes, preprint (2026), \href{https://arxiv.org/abs/2603.10751}{arXiv:2603.10751}.

\bibitem{Gessel16} I. M. Gessel, Lagrange inversion, \emph{J. Combin. Theory Ser. A} \textbf{144} (2016), 212--249. \href{https://doi.org/10.1016/j.jcta.2016.06.018}{doi:10.1016/j.jcta.2016.06.018}.

\bibitem{GS22}
V. Gorin and Y. Sun, Gaussian fluctuations for products of random matrices, \emph{Amer. J. Math.} \textbf{144} (2022), no.~2, 287--393.

\bibitem{GramaQuintXiao26}
I. Grama, J.-F. Quint and H. Xiao, Local limit theorem for the operator norm of products of random matrices, Preprint, \href{https://arxiv.org/abs/2607.19873}{arXiv:2607.19873} (2026).

\bibitem{Hanin26}
B. Hanin, \emph{Neural Networks: a Primer for Mathematicians}, Lecture notes, Princeton University, 2026. Available at \url{https://hanin.princeton.edu/nn-notes.pdf}.

\bibitem{HJ25}
B. Hanin and T. Jiang, Global universality of singular values in products of many large random matrices, Preprint, \href{https://arxiv.org/abs/2503.07872}{arXiv:2503.07872} (2025).

\bibitem{HP21} B. Hanin and G. Paouris, Non-asymptotic results for singular values of Gaussian matrix products, \emph{Geom. Funct. Anal.} \textbf{31} (2021), no. 2, 268--324. \href{https://doi.org/10.1007/s00039-021-00560-w}{doi:10.1007/s00039-021-00560-w}.

\bibitem{Harer}
J. Harer and D. Zagier, The Euler characteristic of the moduli space of curves,
\emph{Inventiones Mathematicae} \textbf{85} (1986), no. 3, 457--485.
MR0848681.

\bibitem{Hooft}
G.~'t Hooft, A planar diagram theory for strong interactions,
\emph{Nuclear Physics B} \textbf{72} (1974), 461--473.

 \bibitem{Isserlis18} L. Isserlis, On a formula for the product-moment coefficient of any order of a normal frequency distribution in any number of variables, \emph{Biometrika} \textbf{12} (1918), no. 1/2, 134--139.

\bibitem{JQ17}
T. Jiang and Y. Qi, Spectral radii of large non-Hermitian random matrices, \emph{J. Theor. Probab.} \textbf{30} (2017), no.~1, 326--364.

\bibitem{KKS16}
M. Kieburg, A. B. J. Kuijlaars and D. Stivigny, Singular value statistics of matrix products with truncated unitary matrices, \emph{Int. Math. Res. Not. IMRN} \textbf{2016} (2016), no.~11, 3392--3424.

\bibitem{KS14}
A. B. J. Kuijlaars and D. Stivigny, Singular values of products of random matrices and polynomial ensembles, \emph{Random Matrices Theory Appl.} \textbf{3} (2014), no.~3, 1450011.

\bibitem{KZ14} A. B. J. Kuijlaars and L. Zhang, Singular values of products of Ginibre random matrices, multiple orthogonal polynomials and hard edge scaling limits, \emph{Comm. Math. Phys.} \textbf{332} (2014), no. 2, 759--781. \href{https://doi.org/10.1007/s00220-014-2064-3}{doi:10.1007/s00220-014-2064-3}.

\bibitem{lando2004graphs}
S. K. Lando and A. K. Zvonkin,
\emph{Graphs on surfaces and their applications},
Encyclopaedia of Mathematical Sciences, vol. 141, Springer-Verlag, Berlin,
2004.
\href{https://doi.org/10.1007/978-3-540-38361-1}{doi:10.1007/978-3-540-38361-1}.

\bibitem{LP82} \'E. Le Page, Th\'eor\`emes limites pour les produits de matrices al\'eatoires, in \emph{Probability Measures on Groups} (Oberwolfach, 1981), Lecture Notes in Mathematics, vol.~928, Springer, Berlin, 1982, 258--303. \href{https://doi.org/10.1007/BFb0093229}{doi:10.1007/BFb0093229}.

\bibitem{LWW23} D.-Z. Liu, D. Wang and Y. Wang, Lyapunov exponent, universality and phase transition for products of random matrices, \emph{Comm. Math. Phys.} \textbf{399} (2023), no. 3, 1811--1855. \href{https://doi.org/10.1007/s00220-022-04584-7}{doi:10.1007/s00220-022-04584-7}.

\bibitem{LWZ16} D.-Z. Liu, D. Wang and L. Zhang, Bulk and soft-edge universality for singular values of products of Ginibre random matrices, \emph{Ann. Inst. H. Poincar\'e Probab. Statist.} \textbf{52} (2016), no. 4, 1734--1762. \href{https://doi.org/10.1214/15-AIHP696}{doi:10.1214/15-AIHP696}.

\bibitem{LW24}
D.-Z. Liu and Y. Wang, Phase transitions for infinite products of large non-Hermitian random matrices, \emph{Ann. Inst. Henri Poincar\'e Probab. Stat.} \textbf{60} (2024), no.~4, 2813--2848.

\bibitem{LZ24} D.-Z. Liu and G. Zou, Edge statistics for random band matrices, preprint (2024), \href{https://arxiv.org/abs/2401.00492v2}{arXiv:2401.00492v2}.

\bibitem{LZ25} D.-Z. Liu and G. Zou, Edge universality for inhomogeneous random matrices, preprint (2025), \href{https://arxiv.org/abs/2508.17838v2}{arXiv:2508.17838v2}.

\bibitem{LZ26} D.-Z. Liu and G. Zou, Edge universality for inhomogeneous random matrices II: Markov chain comparison and critical statistics, preprint (2026), \href{https://arxiv.org/abs/2604.20215}{arXiv:2604.20215}.

\bibitem{MS17}
J. A. Mingo and R. Speicher, \emph{Free Probability and Random Matrices}, Fields Institute Monographs, vol.~35, Springer, New York, 2017.

\bibitem{Mulase}
M. Mulase and A. Waldron, Duality of orthogonal and symplectic matrix integrals
and quaternionic Feynman graphs, Commun. Math. Phys. 240 (2003), no. 3,
553--586. doi:10.1007/s00220-003-0918-1.

\bibitem{Newman86} C. M. Newman, The distribution of Lyapunov exponents: Exact results for random matrices, \emph{Comm. Math. Phys.} \textbf{103} (1986), 121--126. \href{https://doi.org/10.1007/BF01464284}{doi:10.1007/\allowbreak BF01464284}.

\bibitem{DLMF} NIST Digital Library of Mathematical Functions, \href{https://dlmf.nist.gov/5.11}{Section~5.11}, \href{https://dlmf.nist.gov/15.4}{Section~15.4}, and \href{https://dlmf.nist.gov/26.8}{Section~26.8}.

\bibitem{Okounkov} A. Okounkov, Random matrices and random permutations, \emph{Int. Math. Res. Not.} \textbf{2000} (2000), no. 20, 1043--1095. \href{https://doi.org/10.1155/S1073792800000532}{doi:10.1155/S1073792800000532}.

\bibitem{Oseledets68} V. I. Oseledets, \href{https://www.mathnet.ru/eng/mmo214}{A multiplicative ergodic theorem. Lyapunov characteristic numbers for dynamical systems}, \emph{Trans. Moscow Math. Soc.} \textbf{19} (1968), 197--231.

\bibitem{PS23} L. Pastur and V. Slavin, On random matrices arising in deep neural networks: General i.i.d. case, \emph{Random Matrices Theory Appl.} \textbf{12} (2023), 2250046. \href{https://doi.org/10.1142/S2010326322500460}{doi:10.1142/\allowbreak S2010326322500460}.

\bibitem{Peche09} S. P\'ech\'e, Universality results for the largest eigenvalues of some sample covariance matrix ensembles, \emph{Probab. Theory Related Fields} \textbf{143} (2009), 481--516. \href{https://doi.org/10.1007/s00440-007-0133-7}{doi:10.1007/s00440-007-0133-7}.

\bibitem{PZ11} K. A. Penson and K. \.Zyczkowski, Product of Ginibre matrices: Fuss--Catalan and Raney distributions, \emph{Phys. Rev. E} \textbf{83} (2011), 061118. \href{https://doi.org/10.1103/PhysRevE.83.061118}{doi:10.1103/PhysRevE.83.061118}.

\bibitem{PikovskyPoliti16}
A. Pikovsky and A. Politi, \emph{Lyapunov Exponents: A Tool to Explore Complex Dynamics}, Cambridge University Press, Cambridge, 2016.

\bibitem{Raney1960} G. N. Raney, Functional composition patterns and power series reversion, \emph{Trans. Amer. Math. Soc.} \textbf{94} (1960), 441--451.

\bibitem{Redelmeier14} C. E. I. Redelmeier, Real second-order freeness and the asymptotic real second-order freeness of several real matrix models, \emph{Int. Math. Res. Not. IMRN} \textbf{2014} (2014), no. 12, 3353--3395. \href{https://doi.org/10.1093/imrn/rnt043}{doi:10.1093/imrn/rnt043}.

\bibitem{Robbins55} H. Robbins, A remark on Stirling's formula, \emph{Amer. Math. Monthly} \textbf{62} (1955), no. 1, 26--29. \href{https://www.jstor.org/stable/2308012}{JSTOR:2308012}.

\bibitem{SS98} Ya. G. Sinai and A. B. Soshnikov, A refinement of Wigner's semicircle law in a neighborhood of the spectrum edge for random symmetric matrices, \emph{Funct. Anal. Appl.} \textbf{32} (1998), 114--131. \href{https://doi.org/10.1007/BF02482597}{doi:10.1007/BF02482597}.

\bibitem{Sodin07} S. Sodin, Random matrices, nonbacktracking walks, and orthogonal polynomials, \emph{J. Math. Phys.} \textbf{48} (2007), 123503. \href{https://doi.org/10.1063/1.2819599}{doi:10.1063/1.2819599}.

\bibitem{Sodin10} S. Sodin, The spectral edge of some random band matrices, \emph{Ann. of Math.} (2) \textbf{172} (2010), 2223--2251. \href{https://doi.org/10.4007/annals.2010.172.2223}{doi:10.4007/annals.2010.172.2223}.

\bibitem{Sos99} A. Soshnikov, Universality at the edge of the spectrum in Wigner random matrices, \emph{Comm. Math. Phys.} \textbf{207} (1999), 697--733. \href{https://doi.org/10.1007/s002200050743}{doi:10.1007/s002200050743}.

\bibitem{Sos02} A. Soshnikov, A note on universality of the distribution of the largest eigenvalues in certain sample covariance matrices, \emph{J. Stat. Phys.} \textbf{108} (2002), no. 5--6, 1033--1056. \href{https://doi.org/10.1023/A:1019739414239}{doi:10.1023/A:1019739414239}.

\bibitem{TW94} C. A. Tracy and H. Widom, Level-spacing distributions and the Airy kernel, \emph{Comm. Math. Phys.} \textbf{159} (1994), no. 1, 151--174. \href{https://doi.org/10.1007/BF02100489}{doi:10.1007/BF02100489}.

\bibitem{TV04}
A. M. Tulino and S. Verd\'u, Random matrix theory and wireless communications, \emph{Found. Trends Commun. Inform. Theory} \textbf{1} (2004), no.~1, 1--182.

\bibitem{Wick50} G. C. Wick, The evaluation of the collision matrix, \emph{Phys. Rev.} \textbf{80} (1950), no. 2, 268--272. \href{https://doi.org/10.1103/PhysRev.80.268}{doi:10.1103/PhysRev.80.268}.

\bibitem{wigner1955characteristic}
E. P. Wigner, Characteristic vectors of bordered matrices with infinite dimensions, \emph{Ann. of Math.} \textbf{62} (1955), no.~3, 548--564. \href{https://doi.org/10.2307/1970079}{doi:10.2307/1970079}.

\bibitem{wigner1958distribution}
E. P. Wigner, On the distribution of the roots of certain symmetric matrices, \emph{Ann. of Math.} \textbf{67} (1958), no.~2, 325--327. \href{https://doi.org/10.2307/1970008}{doi:10.2307/1970008}.

\end{thebibliography}
\end{document}